\documentclass[11pt]{amsart}
\usepackage[a4paper,margin=28mm]{geometry}
\usepackage{amsmath,amssymb,amsthm,mathtools}
\usepackage[colorlinks=true,linkcolor=blue,citecolor=blue,urlcolor=blue]{hyperref}
\numberwithin{equation}{section}
\newtheorem{theorem}{Theorem}[section]
\newtheorem{proposition}[theorem]{Proposition}
\newtheorem{lemma}[theorem]{Lemma}
\theoremstyle{definition}

\theoremstyle{remark}
\newtheorem{remark}[theorem]{Remark}
\newcommand{\C}{\mathbb C}
\newcommand{\R}{\mathbb R}
\newcommand{\N}{\mathbb N}
\newcommand{\Nzero}{\mathbb N_0}
\newcommand{\Sym}{\operatorname{Sym}}
\newcommand{\Hol}{\mathcal O}
\newcommand{\supp}{\operatorname{supp}}
\newcommand{\rank}{\operatorname{rank}}
\newcommand{\B}{\mathcal B}
\newcommand{\M}{\mathcal M}
\newcommand{\K}{\mathcal K}
\newcommand{\dd}{\,d}
\newcommand{\inner}[2]{\langle #1,#2\rangle}
\title[The Brown-Halmos theorems]{The Brown-Halmos theorems on the Fock-Sobolev spaces}
\author[Jie Qin]{Jie Qin$^*$}
\thanks{The author was supported by the National Natural Science Foundation of China (12501154) and the Science and Technology Research Program of Chongqing Municipal Education Commission (KJQN202400806).}
\author{Youqi Liu}
\address[Jie Qin and Youqi Liu]{School of Mathematics and Statistics,
Chongqing Technology and Business University,
Chongqing 400067, China}
\email{qinjie24520@163.com;yqliu2021@163.com}
\author{Sui Huang}
\address[Sui Huang]{School of Mathematical Sciences,
Chongqing Normal University, Chongqing 401331, China}
\email{huangsui2@163.com}
\date{}
\begin{document}
\begin{abstract}
We establish the Brown-Halmos theorems for Toeplitz operators with
pluriharmonic symbols on the Fock-Sobolev spaces
$F^{2,m}(\C^n)$, where $n,m\geq1$ are integers.
The entire components of the symbols belong to
$\Sym(\C^n)$, the class of functions bounded almost everywhere by
$C_\varepsilon e^{\varepsilon|z|^2}$ for every
$\varepsilon>0$ and a corresponding constant
$C_\varepsilon>0$.
A key result is the characterization of measurable
functions $u$ whose Berezin transform is a finite sum
$\sum_{l=1}^N f_l\overline{g_l}$ with entire factors in
$\Sym(\C^n)$.
Under the bound $|u(z)|\leq Ce^{c|z|^2}$ almost
everywhere, where $C>0$ and $0\leq c<1/2$, we prove
that $u$ has a pluriharmonic representative and coincides
almost everywhere with its Berezin transform.
For $m=1$, a singular square-integrable symbol in dimensions
$n\geq4$ shows that growth control at infinity alone
does not suffice.
Our proof combines differential identities satisfied by the
reproducing kernel with a finite support theorem for
distributions with Gaussian decay.
\end{abstract}
\thanks{$^*$Corresponding author.}
\maketitle

\section{Introduction}\label{S1}

Let $n\geq1$ and $m\geq1$ be integers. We write
$\N=\{1,2,\ldots\}$ and $\Nzero=\N\cup\{0\}$. For $a\in\C$, put
$(a)_m=a(a+1)\cdots(a+m-1)$. The probability measure on $\C^n$
used here is
\begin{equation}\label{E1}
 d\mu_{m,n}(z)
 =
 \frac{|z|^{2m}e^{-|z|^2}}{\pi^n(n)_m}\dd V(z),
\end{equation}
where $dV$ denotes Lebesgue measure on $\R^{2n}$. We identify
$z=x+iy\in\C^n$ with $(x,y)\in\R^{2n}$ and write
$|z|^2=\sum_{j=1}^n|z_j|^2$. For $\ell\in\N$ and an open set
$\Omega\subset\C^\ell$, we denote by $\Hol(\Omega)$ the space of
holomorphic functions on $\Omega$.

The Fock-Sobolev space considered here is
$$
 F^{2,m}(\C^n)
 =
 \Hol(\C^n)\cap L^2(\C^n,d\mu_{m,n}),
$$
with the inner product
$$
 \inner{f}{g}_{m,n}
 =
 \int_{\C^n}f(z)\overline{g(z)}\dd\mu_{m,n}(z),
 \quad
 f,g\in L^2(d\mu_{m,n}).
$$
The ordinary Fock space is
$$
 F^{2,0}(\C^n)=\Hol(\C^n)\cap L^2(d\mu_{0,n}),
 \quad d\mu_{0,n}(z)=\pi^{-n}e^{-|z|^2}\dd V(z).
$$
Cho and Zhu \cite{ChoZhu2012} showed that $F^{2,m}(\C^n)$ consists
precisely of the entire functions whose derivatives of order at most
$m$ belong to $F^{2,0}(\C^n)$, with equivalent weighted and Sobolev
norms. See also \cite[Theorem 5.1]{ChoPark2020}. Cho, Choe and Koo
\cite{ChoChoeKoo2015} extended this characterization to weighted
Fock-Sobolev spaces of arbitrary real order on $\C^n$. For the
operator problems considered here, we use the inner product induced
by \eqref{E1} to define the reproducing kernel and the Berezin
transform.

Let $P_{m,n}$ be the orthogonal projection from
$L^2(d\mu_{m,n})$ onto $F^{2,m}(\C^n)$. For a measurable symbol
$v$, the Toeplitz operator $T_v$ is defined by
$$
 T_vf=P_{m,n}(vf)
$$
for those $f\in F^{2,m}(\C^n)$ for which $vf\in L^2(d\mu_{m,n})$.
Let $K_{m,n}$ be the reproducing kernel and write
$K_z(w)=K_{m,n}(w,z)$ for $z,w\in\C^n$. Then
$$
 f(z)=\inner{f}{K_z}_{m,n},
 \quad
 f\in F^{2,m}(\C^n),
$$
and hence
$$
 T_vf(z)=\inner{vf}{K_z}_{m,n}
$$
whenever $f$ belongs to the domain of $T_v$. We define the Berezin transform of a measurable function $v$ by
$$
 \B_{m,n}[v](z)
 =
 \frac{1}{K_{m,n}(z,z)}
 \int_{\C^n}
 v(w)|K_{m,n}(z,w)|^2\dd\mu_{m,n}(w),
$$
whenever the integral is absolutely convergent for every
$z\in\C^n$. Following the terminology used for this problem in
\cite{LeTikaradze2022,Qin2025}, we say that $\B_{m,n}[v]$ has
finite rank when
$$
 \B_{m,n}[v]
 =
 \sum_{l=1}^N f_l\overline{g_l},
$$
where $N\in\N$ and $f_l,g_l$ are entire on $\C^n$ for
$1\leq l\leq N$.  The growth conditions on the holomorphic
factors will be specified below.

For $c\geq0$, let $\mathcal D_c(\C^n)$ consist of the measurable
functions satisfying
$$
 |u(z)|\leq Ce^{c|z|^2}
$$
almost everywhere for some constant $C>0$. We use the symbol class
$$
 \Sym(\C^n)
 =
 \bigcap_{\varepsilon>0}\mathcal D_\varepsilon(\C^n).
$$
This class, used in \cite{BauerChoeKoo2015,Qin2025}, consists of
locally essentially bounded functions and is closed under multiplication
and complex conjugation. Its entire functions are also closed under
holomorphic differentiation by \cite[Lemma 2.1]{BauerChoeKoo2015}. For
$v\in\Sym(\C^n)$, the operator $T_v$ is densely defined on
$F^{2,m}(\C^n)$. See \cite{BauerChoeKoo2015,Qin2025}.

A function on $\C^n$ is pluriharmonic if it has the form
$f+\overline{g}$ with $f,g\in\Hol(\C^n)$. On the Hardy space of
the unit disc, Brown and Halmos \cite{BrownHalmos1964} characterized,
for bounded symbols, when a product of two Toeplitz operators is
again a Toeplitz operator. They also proved that a zero product has
a zero factor and classified commuting pairs. These results are
commonly referred to as the Brown-Halmos theorems.

The first corresponding results for bounded harmonic symbols on the
Bergman space of the unit disc were obtained by Axler and
\v{C}u\v{c}kovi\'c \cite[Theorem 1]{AxlerCuckovic1991} and Ahern and
\v{C}u\v{c}kovi\'c \cite{AhernCuckovic2001}. Axler and
\v{C}u\v{c}kovi\'c proved that two such operators commute precisely
when both symbols are holomorphic, both are antiholomorphic, or a
nontrivial linear combination of the symbols is constant. For
bounded harmonic symbols $\varphi,\psi$, Ahern and
\v{C}u\v{c}kovi\'c proved that $T_\varphi T_\psi=T_u$ forces
$u=\varphi\psi$ and either $\overline{\varphi}$ or $\psi$ to be
holomorphic, assuming
$$
 u\in C^2(\mathbb D)\cap L^\infty(\mathbb D),
 \quad (1-|z|^2)^2\partial_z\partial_{\overline z}u
 \in L^\infty(\mathbb D).
$$
Their theorem also settles the zero product problem for bounded
harmonic symbols. Ahern \cite{Ahern2004} subsequently removed these
differentiability assumptions on the bounded symbol $u$ by studying
the range of the Berezin transform. For commuting operators on the
ball and finite sums of Toeplitz products on the disc and polydisc,
we refer to
\cite{ChoeKooLee2008,ChoeKooLee2009,Zheng1998}.

Le and Tikaradze
\cite[Corollaries 1.2 and 1.3]{LeTikaradze2022} established the
Brown-Halmos theorem for bounded pluriharmonic symbols on weighted
Bergman spaces of the unit ball in $\C^n$. For the weight
$(1-|z|^2)^b$, where $b\in\Nzero$, their product theorem assumes
that the resulting symbol is bounded and belongs to
$C^{2n+2+2b}$. They also characterize finite rank products and
commutators. A central step is their description of finite rank
Berezin transforms \cite[Theorem 1.4]{LeTikaradze2022}, which
implies pluriharmonicity under the stated boundedness and smoothness
assumptions. Their method connects the structure of the range of the
Berezin transform with algebraic properties of Toeplitz operators.

On the ordinary Fock space, the Berezin transform is the Gaussian
transform
$$
 \B_{0,n}[u](z)
 =
 \pi^{-n}
 \int_{\C^n}u(w)e^{-|z-w|^2}\dd V(w),
 \quad z\in\C^n,
$$
which is defined, in particular, for
$u\in\mathcal D_c(\C^n)$ whenever $0\leq c<1$. Bauer
\cite{Bauer2009} used integral transforms to obtain exact composition
formulas for classes of possibly unbounded Toeplitz operators. Bauer
and Lee \cite{BauerLee2011} studied the commutant of a Toeplitz
operator with a nonconstant radial symbol in one complex variable
under polynomial growth assumptions. Bauer and Le
\cite{BauerLe2011} extended the radial commutant results to several
variables and gave zero product examples showing the role of symbol
growth. These radial results do not provide a classification for
general pluriharmonic symbols.

The classification of commuting pairs and the single
zero product problem remain open on the ordinary Fock space for
pluriharmonic symbols whose entire components belong to
$\Sym(\C^n)$, even in one complex variable \cite{Qin2025}. For the
smaller class of harmonic symbols whose holomorphic components are
of exponential type, meaning that
$$
 |f(z)|\leq Ce^{A|z|}
$$
for some $C,A>0$ and all $z\in\C$, Bauer, Choe and Koo
\cite{BauerChoeKoo2015} obtained explicit descriptions of commuting
and semi-commuting pairs in one variable by studying the fixed points
of $\B_{0,1}$. Their zero product theorem
\cite[Theorem 4.2]{BauerChoeKoo2015} requires both
$$
 T_\varphi T_\psi=0
 \quad\text{and}\quad
 T_\psi T_\varphi=0,
$$
leaving the problem for a single product unresolved. Moreover, the
commuting and semi-commuting pairs in their classification show that
the classical Brown-Halmos alternatives already fail on the ordinary
Fock space within the exponential-type class.

For positive Fock-Sobolev order, several rigidity results are known.
For $F^{2,m}(\C^n)$ with $m>0$, Qin
\cite[Theorem A]{Qin2022} proved that
$$
 T_fT_{\overline g}=T_{f\overline g}
$$
forces $f$ or $g$ to be constant when both functions are finite
linear combinations of reproducing kernels. This conclusion was
extended to finite sums of exponential polynomials in
\cite[Theorem B]{QinCAOT2024}, and to further classes in
\cite[Theorem 7]{QinIJPA2026}. Qin and Liu
\cite[Theorem 5]{QinLiu2025} classified commuting pairs with
harmonic symbols whose holomorphic components are of exponential
type. In one complex variable, Qin \cite[Theorem 1]{Qin2025} proved that,
for $m>0$, a symbol
$u\in L^2(d\mu_{m,1})$ is harmonic whenever
$\B_{m,1}[u]$ has finite rank with entire factors in $\Sym(\C)$.
This yields the Brown-Halmos theorems for harmonic symbols with
components in $\Sym(\C)$
\cite[Corollaries 3 and 4]{Qin2025}. The present paper develops the
corresponding theory on $\C^n$.

The passage from one to several variables is not formal. The
one-dimensional argument in \cite[Lemma 5]{Qin2025} uses
$$
 |z\overline w|^{2m}
 =
 |z|^{2m}|w|^{2m}
$$
to cancel the denominator arising from the reproducing kernel against
the radial weight. In several variables, the corresponding
denominator depends on
$$
 z\cdot\overline w
 =
 \sum_{j=1}^n z_j\overline{w_j},
$$
which vanishes on a nontrivial complex hyperplane, whereas the weight
is $|w|^{2m}$. Separating the kernel into its exponential and
polynomial parts therefore produces terms that need not be integrable
individually. The finite correction formula used in one variable
cannot be extended by simply replacing $z\overline w$ with
$z\cdot\overline w$.

Moreover, square integrability alone is insufficient in higher
dimension. Theorem \ref{T3} gives, for $n\geq4$, a nonpluriharmonic
symbol $u_0\in L^2(d\mu_{1,n})$ such that
$$
 \B_{1,n}[u_0]=|z_1|^2.
$$
The symbol has only quadratic growth at infinity but is unbounded
near the origin. We therefore impose a global Gaussian bound on $u$
and retain the class $\Sym(\C^n)$ for the entire factors. Our first
result is the following finite rank characterization.

\begin{theorem}\label{T1}
Let $n\geq1$, $m\geq1$ and $N\geq1$ be integers, and let
$0\leq c<1/2$. Suppose that
$u\in\mathcal D_c(\C^n)$ and
$f_l,g_l\in\Hol(\C^n)\cap\Sym(\C^n)$ for
$1\leq l\leq N$. The identity
\begin{equation}\label{E2}
 \B_{m,n}[u]
 =
 \sum_{l=1}^N f_l\overline{g_l}
\end{equation}
holds if and only if there are
$h,k\in\Hol(\C^n)\cap\Sym(\C^n)$ such that
$u=h+\overline{k}$ almost everywhere and
$$
 \sum_{l=1}^N f_l(z)\overline{g_l(z)}
 =
 h(z)+\overline{k(z)},
 \quad z\in\C^n.
$$
\end{theorem}

For $n=1$, the measure in \eqref{E1} agrees with that in
\cite{Qin2025} because $(1)_m=m!$, and the growth bound implies
\begin{align*}
 \|u\|_{L^2(d\mu_{m,1})}^2
 &\leq
 \frac{C^2}{\pi m!}
 \int_\C
 |z|^{2m}e^{-(1-2c)|z|^2}\dd V(z)=
 \frac{C^2}{(1-2c)^{m+1}}
 <\infty.
\end{align*}
The one-dimensional conclusion therefore follows from
\cite[Theorem 1]{Qin2025}. The proof given here treats all
$n\geq1$ simultaneously and does not use the one-dimensional kernel
cancellation described above. The theorem assumes no differentiability
of $u$ and applies, in particular, when $u\in\Sym(\C^n)$.

The rigidity in Theorem \ref{T1} is specific to positive Sobolev
order. On the ordinary Fock space, Bauer, Choe and Koo
\cite[Theorem 3.11]{BauerChoeKoo2015} characterized the fixed points
of $\B_{0,n}$ that are finite sums
$\sum_{l=1}^N f_l\overline{g_l}$, with entire factors in
$\Sym(\C^n)$, by convergent series of eigenfunctions of the
Laplacian. Their Fourier inversion formula
\cite[Remark 3.15]{BauerChoeKoo2015} also reconstructs symbols whose
Berezin transforms need not be pluriharmonic. For example, Gaussian
integration gives
$$
 \B_{0,n}[|w_1|^2-1](z)
 =
 |z_1|^2,
 \quad z\in\C^n,
$$
although neither function is pluriharmonic. In contrast, Theorem
\ref{T1} forces both the symbol and its finite rank Berezin transform
to be pluriharmonic for every positive integral Sobolev order under
the stated global bound.

We now apply this analytic rigidity to products, zero products and
commuting pairs of Toeplitz operators.

\begin{theorem}\label{T2}
Let $n\geq1$ and $m\geq1$ be integers, and let
$f,g,h,k\in\Hol(\C^n)\cap\Sym(\C^n)$. Write
$$
 \varphi=f+\overline g
 \quad\text{and}\quad
 \psi=h+\overline k.
$$
The following statements hold for the Toeplitz operators on
$F^{2,m}(\C^n)$.
\begin{enumerate}
\item[(a)]
For $0\leq c<1/2$ and $u\in\mathcal D_c(\C^n)$,
$T_\varphi T_\psi=T_u$ if and only if
$u=\varphi\psi$ almost everywhere and either
$\overline\varphi$ or $\psi$ is holomorphic.

\item[(b)]
$T_\varphi T_\psi=0$ if and only if
$\varphi=0$ or $\psi=0$.

\item[(c)]
$T_\varphi T_\psi=T_\psi T_\varphi$ if and only if both symbols
are holomorphic, both symbols are antiholomorphic, or there are
constants $c_1,c_2\in\C$, not both zero, such that
$c_1\varphi+c_2\psi$ is constant.
\end{enumerate}
\end{theorem}

For $n=1$, Theorem \ref{T2} follows from
\cite[Corollaries 3 and 4]{Qin2025} under the stated growth bound
on $u$. In higher dimensions, Theorem \ref{T1} supplies the finite rank
characterization needed for the operator identities. The symbol class
$\Sym(\C^n)$ is larger than the exponential-type class in the explicit
one-variable Fock classification of \cite{BauerChoeKoo2015}. The
alternatives in Theorem \ref{T2} agree with those on the Hardy and
Bergman spaces, while part (a) requires only a global growth bound
on the measurable symbol $u$.

The contrast with the ordinary Fock space is already visible for
coordinate symbols. When $n\geq2$, ordinary Fock reproduction gives
$$
 T_{z_1}T_{\overline{z}_2}
 =
 T_{z_1\overline{z}_2}
 =
 T_{\overline{z}_2}T_{z_1}.
$$
These nonconstant symbols satisfy none of the alternatives in
Theorem \ref{T2}(c), and neither $\overline{z}_1$ nor
$\overline{z}_2$ is holomorphic. However, both identities fail for positive integral Sobolev order by
Theorem \ref{T2}. This example distinguishes the classification on
$F^{2,m}(\C^n)$ from that on the ordinary Fock space. The proof of
Theorem \ref{T2} is given in Section \ref{S4}.

The global bound on $u$ cannot be replaced by square integrability
and a growth condition only at infinity. The obstruction already
occurs when the Berezin transform is the polynomial $|z_1|^2$.

\begin{theorem}\label{T3}
Let $m=1$ and let $n\geq4$ be an integer. For
$z\in\C^n\setminus\{0\}$, put $t=|z|^2>0$ and define
\begin{equation}\label{E20}
 u_0(z)
 =
 |z_1|^2-1
 -
 \left(1-\frac{|z_1|^2}{t}\right)
 \left(\frac1t+\frac1{t^2}\right).
\end{equation}
Set $u_0(0)=a$, where $a\in\C$ is arbitrary. Then
$u_0\in L^2(d\mu_{1,n})$ and
$$
 \B_{1,n}[u_0](z)
 =
 |z_1|^2,
 \quad z\in\C^n.
$$
The symbol $u_0$ has at most quadratic growth at infinity but is
not locally essentially bounded at the origin. In particular, it
has no pluriharmonic representative on $\C^n$.
\end{theorem}

The singularity in Theorem \ref{T3} is square integrable for
$n\geq4$, so the one-dimensional $L^2$ conclusion in
\cite[Theorem 1]{Qin2025} does not extend to all higher dimensions.
The proof in Section \ref{S6} isolates the local obstruction without
increasing the growth at infinity.

To prove Theorem \ref{T1}, we apply Euler differential operators to
the polarized identity \eqref{E2}. An inverse Berezin formula converts
the resulting remainder into the Laplace transform of a distribution
with Gaussian decay. Theorem \ref{T4} gives finite support by applying
the one-dimensional result in Theorem \ref{T5} to exponentially weighted
coordinate projections. Local boundedness of $u$ and the kernel
vanishing conditions then force the distribution to be zero by
Proposition \ref{P2}. Lemma \ref{L7} then makes $\B_{m,n}[u]$
pluriharmonic, and reproduction and injectivity yield
$u=\B_{m,n}[u]$ almost everywhere.

\section{Notation and preliminaries}\label{S2}

We use $z\cdot\eta=\sum_{j=1}^n z_j\eta_j$ for $z,\eta\in\C^n$. For arbitrary $\ell\in\N$, $\alpha\in\Nzero^\ell$ and $\xi\in\C^\ell$, write $|\alpha|=\sum_j\alpha_j$, $\alpha!=\prod_j\alpha_j!$ and $\xi^\alpha=\prod_j\xi_j^{\alpha_j}$. The relation $\beta\leq\alpha$ means $\beta_j\leq\alpha_j$ for every $j$, and $\binom{\alpha}{\beta}=\alpha!/(\beta!(\alpha-\beta)!)$. For $f\in\Hol(\C^n)$, define $f^*(\eta)=\overline{f(\overline{\eta})}$ for $\eta\in\C^n$. An entire function $F(z,\eta)=\sum_{\alpha,\beta\in\Nzero^n}c_{\alpha,\beta}z^\alpha\eta^\beta$ has, for $(p,q)\in\Nzero^2$, the component of bidegree $(p,q)$ given by
$$
 F_{p,q}(z,\eta)=\sum_{|\alpha|=p,\ |\beta|=q}c_{\alpha,\beta}z^\alpha\eta^\beta.
$$
Write $\partial_z=(\partial_{z_1},\ldots,\partial_{z_n})$ and $\overline{\partial}_z=(\partial_{\overline{z}_1},\ldots,\partial_{\overline{z}_n})$, with the usual complex derivatives, and set $\partial_z^\alpha=\prod_j\partial_{z_j}^{\alpha_j}$ for $\alpha\in\Nzero^n$. As in \cite[Section 2]{BauerChoeKoo2015}, we use the scaled Laplacian
\begin{equation}\label{E25}
 \Delta_z=\partial_z\cdot\overline{\partial}_z
 =\sum_{j=1}^n\partial_{z_j}\partial_{\overline{z}_j}.
\end{equation}
The same conventions apply to the variables $w$ and $\eta$.

We use the derivative invariance of $\Hol(\C^n)\cap\Sym(\C^n)$
recalled in Section \ref{S1} and the Cauchy estimate on polydiscs obtained by iterating \cite[IV.2.14]{Conway1978}. For $\ell\in\N$, any entire function on $\C^\ell$ vanishing on a nonempty open set is identically zero, by the one-variable identity theorem \cite[IV.3.7]{Conway1978} applied along complex lines.

We will use one Gaussian estimate to handle polynomial factors.
As in \cite[proof of Lemma 2.1]{BauerChoeKoo2015}, for
$r\in\Nzero$ and $a>0$, put
$C_{r,a}=\sup_{t\geq0}(1+t)^re^{-at^2/4}<\infty$.
For $\ell\in\N$, $M\geq0$ and $w\in\C^\ell$,
the inequality $M|w|\leq a|w|^2/4+M^2/a$ and the
Gaussian identity \cite[(2.1)]{BauerChoeKoo2015}, with
its parameters $t=1/a$ and $z=0$, give
\begin{equation}\label{E46}
 \begin{aligned}
 \pi^{-\ell}\int_{\C^\ell}e^{-a|w|^2}\dd V(w)&=a^{-\ell},\quad
 (1+|w|)^re^{-a|w|^2+M|w|}
 \leq C_{r,a}e^{M^2/a}e^{-a|w|^2/2}.
 \end{aligned}
\end{equation}
The Gaussian majorant is integrable. For a polynomial $p$ in $w,\overline{w}$,
$c\geq0$ and $\varepsilon>0$, this absorption
estimate also gives $pv\in\mathcal D_{c+\varepsilon}(\C^n)$
whenever $v\in\mathcal D_c(\C^n)$. 

Throughout the remainder of this paper, $\|\cdot\|_{m,n}$ denotes the norm of $F^{2,m}(\C^n)$ and $\kappa=(n)_m$. The kernel of $F^{2,0}(\C^n)$ is $K_{0,n}(z,w)=e^{z\cdot\overline{w}}$. Angular integration of Taylor series gives an orthogonal monomial basis for $F^{2,m}(\C^n)$, and polar integration gives
\begin{equation}\label{E3}
 \|z^\alpha\|_{m,n}^2
 =\frac{\alpha!(n+|\alpha|)_m}{\kappa},
 \quad\text{for }\alpha\in\Nzero^n.
\end{equation}
For $z,w\in\C^n$, we obtain
$$
 K_{m,n}(z,w)
 =\kappa\sum_{\alpha\in\Nzero^n}
 \frac{z^\alpha\overline{w}^\alpha}{\alpha!(n+|\alpha|)_m}
 =\kappa\sum_{k=0}^\infty\frac{(z\cdot\overline{w})^k}{k!(n+k)_m}.
$$
Thus $K_{m,n}(z,w)=K(z\cdot\overline{w})$ for an entire function
$K$. For $m\geq1$ and $k\in\Nzero$, the beta integral gives
$$
 \int_0^1\tau^{n+k-1}(1-\tau)^{m-1}\dd\tau
 =\frac{(n+k-1)!(m-1)!}{(n+k+m-1)!}
 =\frac{(m-1)!}{(n+k)_m}.
$$
Expanding $e^{s\tau}$ and integrating term by term yields, for $s\in\C$,
\begin{equation}\label{E4}
 K(s)=\kappa\sum_{k=0}^\infty\frac{s^k}{k!(n+k)_m}
 =\frac{\kappa}{(m-1)!}\int_0^1 e^{s\tau}\tau^{n-1}(1-\tau)^{m-1}\dd\tau.
\end{equation}
Termwise integration is justified by uniform absolute convergence
for $\tau\in[0,1]$ and $s$ in compact subsets of $\C$. For $m=0$, the convention $(a)_0=1$ gives $\kappa=1$, and \eqref{E3} and the series in \eqref{E4} remain valid with $K(s)=e^s$. The integral representation in \eqref{E4} requires $m\geq1$. In both cases, $K(0)=1$ and $|K(s)|\leq e^{|s|}$ for $s\in\C$.

We record the kernel estimates used below.
For an integer $m\geq0$, the bound
$0<\kappa/(n+k+r)_m\leq1$ for $k,r\in\Nzero$
and termwise differentiation of the normally convergent
series in \eqref{E4} give
\begin{equation}\label{E41}
 K^{(r)}(t)=\kappa\sum_{k=0}^\infty
 \frac{t^k}{k!(n+k+r)_m},
 \quad |K^{(r)}(t)|\leq e^{|t|}
\end{equation}
for $r\in\Nzero$ and $t\in\C$.
For $0\leq c<1$ and $v\in\mathcal D_c(\C^n)$, choose
$C_v>0$, depending only on its growth bound, such that
$|v(w)|\leq C_ve^{c|w|^2}$ almost everywhere.
The chain rule gives the following identity for
$\alpha,\beta\in\Nzero^n$ and $z,\eta,w\in\C^n$.
$$
 \partial_z^\alpha\partial_\eta^\beta
 \bigl(K(z\cdot\overline{w})K(w\cdot\eta)\bigr)
 =\overline{w}^\alpha w^\beta
 K^{(|\alpha|)}(z\cdot\overline{w})
 K^{(|\beta|)}(w\cdot\eta).
$$
For $M>0$ and $z,\eta\in\C^n$ with
$|z|+|\eta|\leq M$, this identity and \eqref{E41} give
\begin{equation}\label{E42}
 \begin{aligned}
 &\frac{|v(w)|\,|w|^{2m}e^{-|w|^2}}{\pi^n\kappa}
 \left|\partial_z^\alpha\partial_\eta^\beta
 \bigl(K(z\cdot\overline{w})K(w\cdot\eta)\bigr)\right|\\
 &\quad\leq\frac{C_v}{\pi^n\kappa}
 |w|^{2m+|\alpha|+|\beta|}
 e^{-(1-c)|w|^2+M|w|}
 \end{aligned}
\end{equation}
for almost every $w\in\C^n$. The right-hand side is integrable by
\eqref{E46} with $a=1-c>0$.
The same coefficient bound gives the following estimate
for the double series of absolute values.
\begin{equation}\label{E47}
 \begin{aligned}
 &\sum_{\gamma,\delta\in\Nzero^n}
 \frac{\kappa^2
 |z^\gamma\eta^\delta\overline{w}^\gamma w^\delta|}
 {\gamma!\delta!(n+|\gamma|)_m(n+|\delta|)_m}
\leq
 \exp\!\left(\sum_{j=1}^n(|z_j|+|\eta_j|)|w_j|\right)
 \leq e^{(|z|+|\eta|)|w|}.
\end{aligned}
\end{equation}
On $|z|+|\eta|\leq M$, multiplication by
$|v(w)|\,|w|^{2m}e^{-|w|^2}/(\pi^n\kappa)$ gives
the majorant in \eqref{E42} with $\alpha=\beta=0$.
Dominated convergence \cite[Theorem 2.24]{Folland1999}
therefore justifies parameter differentiation of every order under
the integral, as well as termwise integration of the kernel series.
In particular,
$$
 \int_{\C^n}v(w)K(z\cdot\overline{w})K(w\cdot\eta)
 \dd\mu_{m,n}(w)
$$
is entire in $(z,\eta)$, and the integrated kernel
series converges normally.

To decompose the kernel in \eqref{E4}, let $m\geq1$ be an integer, put $d=n+m-1$, and set
$$
 p(\tau)=\tau^{n-1}(1-\tau)^{m-1},\quad\text{for }\tau\in\C.
$$
For $s\in\C$, define the polynomials
\begin{equation}\label{E30}
 \begin{aligned}
 P(s)&=\frac{\kappa}{(m-1)!}
 \sum_{j=0}^{d-1}(-1)^j p^{(j)}(1)s^{d-j-1},\\
 Q(s)&=-\frac{\kappa}{(m-1)!}
 \sum_{j=0}^{d-1}(-1)^j p^{(j)}(0)s^{d-j-1}.
 \end{aligned}
\end{equation}

\begin{lemma}\label{L1}
Let $m\geq1$ be an integer and let $K,P,Q$ be defined by \eqref{E4} and \eqref{E30}. Then $\deg P=n-1$, $\deg Q=m-1$, and
\begin{equation}\label{E5}
 s^dK(s)=e^sP(s)+Q(s),\quad\text{for }s\in\C.
\end{equation}
Define operators on $\Hol(\C^n\times\C^n)$ in the independent variables $z,\eta\in\C^n$ by
$$
 E_z=\sum_{j=1}^n z_j\partial_{z_j},\quad
 D_z=\prod_{j=0}^{m-1}(E_z+n+j),\quad
 A_z=\prod_{j=0}^{m-1}(E_z-j),
$$
and define $E_\eta,D_\eta,A_\eta$ in the same way. Then $D_zK(z\cdot\eta)=\kappa e^{z\cdot\eta}$ for $z,\eta\in\C^n$. For $H\in\Hol(\C^n\times\C^n)$, the identity
\begin{equation}\label{E6}
 s^dD_zD_\eta(s^{-d}H)=A_zA_\eta H,\quad s=z\cdot\eta,
\end{equation}
holds wherever $s\ne0$.
\end{lemma}

\begin{proof}
For $s\in\C\setminus\{0\}$ and an integer $0\leq j\leq d-1$, integration by parts gives
$$
 s\int_0^1e^{s\tau}p^{(j)}(\tau)\dd\tau
 =e^sp^{(j)}(1)-p^{(j)}(0)
 -\int_0^1e^{s\tau}p^{(j+1)}(\tau)\dd\tau.
$$
Iterating this identity in \eqref{E4} and using $p^{(d)}=0$, we obtain
$$
 s^dK(s)=\frac{\kappa}{(m-1)!}
 \sum_{j=0}^{d-1}(-1)^j s^{d-j-1}
 \bigl(e^sp^{(j)}(1)-p^{(j)}(0)\bigr).
$$
By \eqref{E30}, this is \eqref{E5} for $s\ne0$. Both sides are entire, so the identity also holds at $s=0$. Since
$$
 p^{(j)}(1)=0\quad\text{for all }0\leq j<m-1,\quad
 p^{(m-1)}(1)=(-1)^{m-1}(m-1)!,
$$
the definition of $P$ in \eqref{E30} gives $\deg P\leq d-m=n-1$.
The coefficient of $s^{n-1}$ is
$$
 \frac{\kappa(-1)^{m-1}}{(m-1)!}p^{(m-1)}(1)=\kappa\ne0,
$$
so $\deg P=n-1$. The same argument at $\tau=0$ gives $\deg Q=m-1$.

For $s=z\cdot\eta$ and $k\in\N$, the chain rule gives
$$
 E_zs^k=\sum_{j=1}^n z_j k s^{k-1}\eta_j=ks^k.
$$
The same identity holds for $k=0$, since $E_z1=0$. Hence, for $k\in\Nzero$, we have
$$
 E_zs^k=ks^k,\quad
 D_zs^k=\prod_{j=0}^{m-1}(n+k+j)s^k=(n+k)_m s^k.
$$
The normal convergence of the series in \eqref{E4} permits termwise differentiation, which gives
$$
 D_zK(s)
 =\kappa\sum_{k=0}^\infty\frac{D_zs^k}{k!(n+k)_m}
 =\kappa\sum_{k=0}^\infty\frac{s^k}{k!}
 =\kappa e^s.
$$
To prove \eqref{E6}, work on the open set $\{(z,\eta)\in\C^n\times\C^n:z\cdot\eta\ne0\}$ and recall that $s=z\cdot\eta$ and $d=n+m-1$. For $j\in\{0,\ldots,m-1\}$ and $H\in\Hol(\C^n\times\C^n)$, the product rule gives
$$
 s^d(E_z+n+j)(s^{-d}H)
 =(E_z+n+j-d)H=(E_z+1-m+j)H.
$$
Composing these identities for $j=0,\ldots,m-1$ gives
$$
 s^dD_z(s^{-d}H)
 =\left[\prod_{j=0}^{m-1}(E_z+1-m+j)\right]H=A_zH.
$$
The same calculation in $\eta$ gives $s^dD_\eta(s^{-d}H)=A_\eta H$. Applying the $z$ identity to $A_\eta H$ now yields
$$
 s^dD_zD_\eta(s^{-d}H)
 =s^dD_z(s^{-d}A_\eta H)=A_zA_\eta H,
$$
which proves \eqref{E6} on the stated open set.
\end{proof}

For $0\leq c<1$, $v\in\mathcal D_c(\C^n)$ and $z,\eta\in\C^n$, define
$$
 \M[v](z,\eta)=\pi^{-n}\int_{\C^n}
 v(w)e^{-|w|^2+z\cdot\overline{w}+w\cdot\eta}\dd V(w).
$$
Each parameter derivative of the integrand is bounded,
for $R>0$ and $|z|+|\eta|\leq R$, by a constant times
$(1+|w|)^re^{-(1-c)|w|^2+R|w|}$, where $r$ is its order.
By \eqref{E46} with $a=1-c>0$, differentiation under the
integral is justified locally uniformly, so $\M[v]$ is entire.
For $z\in\C^n$, its diagonal is related to the ordinary Fock Berezin transform by
$$
 \B_{0,n}[v](z)=e^{-|z|^2}\M[v](z,\overline{z})
 =\pi^{-n}\int_{\C^n}v(z+w)e^{-|w|^2}\dd V(w).
$$
By \cite[Lemma 2.9]{BauerChoeKoo2015}, two entire functions on $\C^n\times\C^n$ that agree at $(z,\overline{z})$ for every $z\in\C^n$ agree everywhere.

The next lemma gives an integral inverse Berezin formula for finite
sums. The related heat series and positive-time formula appear in
\cite[Proposition 3.6 and Lemma 3.7]{BauerChoeKoo2015}.
The integral proof also verifies the required growth bound.

\begin{lemma}\label{L2}
Let $N\in\N$. Suppose that, for $z,\eta\in\C^n$,
$$
 G(z,\eta)=\sum_{l=1}^N a_l(z)b_l(\eta),
$$
where $a_l,b_l\in\Hol(\C^n)\cap\Sym(\C^n)$ for $l\in\{1,\ldots,N\}$.
There is a smooth function $h\in\Sym(\C^n)$ such that
\begin{equation}\label{E7}
 \M[h](z,\eta)=e^{z\cdot\eta}G(z,\eta) 
\end{equation}
for $z,\eta\in\C^n$. One may take
$$
 h(z)=\pi^{-n}\int_{\C^n}G(z+w,\overline{z}-\overline{w})e^{-|w|^2}\dd V(w),
 \quad\text{for }z\in\C^n.
$$
\end{lemma}

\begin{proof}
We first verify convergence and growth of the proposed integral.
For every $\varepsilon>0$, the assumptions give a constant
$C_\varepsilon>0$, depending on $\varepsilon$ and the fixed entire
factors but not on $z,w$, such that
$$
 |G(z+w,\overline{z}-\overline{w})|
 \leq C_\varepsilon
 e^{\varepsilon(|z+w|^2+|z-w|^2)}
 =C_\varepsilon e^{2\varepsilon(|z|^2+|w|^2)}
 \quad\text{for }z,w\in\C^n.
$$
The choice $0<\varepsilon<1/2$ allows us to apply \eqref{E46}
with $a=1-2\varepsilon$, which proves absolute convergence and gives
$$
 |h(z)|\leq C_\varepsilon(1-2\varepsilon)^{-n}
 e^{2\varepsilon|z|^2},\quad z\in\C^n.
$$
Since $\varepsilon$ can be arbitrarily small, $h\in\Sym(\C^n)$.
The derivative property recalled in Section \ref{S2}
gives the same bound for every real parameter derivative,
with constants depending on its order. Formula \eqref{E46}
then permits differentiation under the integral locally
uniformly in $z$, so $h\in C^\infty(\C^n)$.

To prove \eqref{E7}, we compute $\B_{0,n}[h]$ and then polarize.
The same growth bound gives the following estimate for $0<\varepsilon<1/4$ and $z,v,w\in\C^n$.
\begin{align*}
 &\quad|G(z+v+w,\overline{z}+\overline{v}-\overline{w})|e^{-|v|^2-|w|^2}\leq C_\varepsilon e^{4\varepsilon|z|^2}
 e^{-(1-4\varepsilon)(|v|^2+|w|^2)}.
 \end{align*}
This bound is integrable by \eqref{E46} with $\ell=2n$ and $a=1-4\varepsilon>0$.
Fubini's theorem \cite[Theorems 2.37 and 2.39]{Folland1999}
therefore applies to the convolution formula for $\B_{0,n}[h]$.
The unitary substitution
$$
 \xi=\frac{v+w}{\sqrt2},\quad \theta=\frac{v-w}{\sqrt2}
$$
preserves both $|v|^2+|w|^2$ and Lebesgue measure, so
\begin{align*}
 \B_{0,n}[h](z)
 &=\pi^{-2n}\int_{\C^n}\int_{\C^n}
 G(z+v+w,\overline{z}+\overline{v}-\overline{w})
 e^{-|v|^2-|w|^2}\dd V(v)\dd V(w)\\
 &=\pi^{-2n}\int_{\C^n}\int_{\C^n}
 G(z+\sqrt2\xi,\overline{z}+\sqrt2\overline{\theta})
 e^{-|\xi|^2-|\theta|^2}\dd V(\xi)\dd V(\theta).
 \end{align*}
The functions
$$\xi\mapsto a_l(z+\sqrt2\xi)\quad\text{and}\quad \theta\mapsto\overline{b_l(\overline{z}+\sqrt2\overline{\theta})}$$
belong to $\Hol(\C^n)\cap\Sym(\C^n)$ for fixed $z\in\C^n$ and $l\in\{1,\ldots,N\}$,
and hence to $F^{2,0}(\C^n)$. Reproduction at zero, with
$K_{0,n}(\cdot,0)=1$, gives
\begin{align*}
 \pi^{-n}\int_{\C^n}a_l(z+\sqrt2\xi)e^{-|\xi|^2}\dd V(\xi)
 &=a_l(z),\\
 \pi^{-n}\int_{\C^n}b_l(\overline{z}+\sqrt2\overline{\theta})e^{-|\theta|^2}\dd V(\theta)
 &=b_l(\overline{z}),
\end{align*}
where the second identity is the conjugate reproducing identity.
Substituting the finite sum defining $G$ into the double integral
and applying these two identities, we obtain
$$
 \B_{0,n}[h](z)=\sum_{l=1}^N a_l(z)b_l(\overline{z})
 =G(z,\overline{z})
 \quad\text{for }z\in\C^n.
$$
Recalling the relation between $\M$ and $\B_{0,n}$, we have
$$
 \M[h](z,\overline{z})
 =e^{|z|^2}\B_{0,n}[h](z)
 =e^{|z|^2}G(z,\overline{z})
 \quad\text{for }z\in\C^n.
$$
Both $\M[h](z,\eta)$ and $e^{z\cdot\eta}G(z,\eta)$ are entire
on $\C^n\times\C^n$, so uniqueness of polarization
\cite[Lemma 2.9]{BauerChoeKoo2015} gives \eqref{E7}.
\end{proof}

We identify $\C^n$ with $\R^{2n}$ when using distributions. For $\ell\in\N$ and an open set $\Omega\subset\R^\ell$,
let $\mathcal D(\Omega)=C_c^\infty(\Omega)$ denote the space
of complex-valued smooth functions on $\Omega$ whose supports
are compact subsets of $\Omega$. A distribution $\nu\in\mathcal D'(\Omega)$ is a complex-linear functional $\nu:\mathcal D(\Omega)\to\C$ such that, for every compact set $Q\subset\Omega$, there are $C_Q>0$ and $N_Q\in\Nzero$ with
$$
 |\langle\nu,\phi\rangle|\leq C_Q\max_{|\gamma|\leq N_Q}\sup_Q|\partial^\gamma\phi|
$$
for all $\phi\in\mathcal D(\Omega)$ with $\supp\phi\subset Q$, where $\gamma\in\Nzero^\ell$ and $\partial^\gamma$ denotes real partial differentiation. On $\C^n$, writing $w=x+iy$ and $\gamma=(\alpha,\beta)\in\Nzero^n\times\Nzero^n$, this means $\partial^\gamma=\partial_x^\alpha\partial_y^\beta$ and $|\gamma|=|\alpha|+|\beta|$. This is the distribution space in \cite[Definition 2.1.1]{Hormander2003}. The pairing $\langle\nu,\phi\rangle=\nu(\phi)$ is bilinear.

 Each $h\in L^1_{\mathrm{loc}}(\Omega)$ is identified with
the distribution defined by
$$
 \langle h,\phi\rangle=\int_\Omega h(x)\phi(x)\dd x,
 \quad\text{for }\phi\in\mathcal D(\Omega).
$$
For $b\in\Omega$, let $\delta_b\in\mathcal D'(\Omega)$ denote the Dirac distribution at $b$, defined by
$$
 \langle\delta_b,\phi\rangle=\phi(b),
 \quad\text{for }\phi\in\mathcal D(\Omega).
$$
Distributional differentiation and multiplication by a smooth function are defined, for arbitrary $\nu\in\mathcal D'(\Omega)$, $\gamma\in\Nzero^\ell$, $a\in C^\infty(\Omega)$ and $\phi\in\mathcal D(\Omega)$, by
\begin{equation}\label{E26}
 \langle\partial^\gamma\nu,\phi\rangle=(-1)^{|\gamma|}\langle\nu,\partial^\gamma\phi\rangle,
 \quad \langle a\nu,\phi\rangle=\langle\nu,a\phi\rangle.
\end{equation}
For an open set $U\subset\Omega$ and $\phi\in C_c^\infty(U)$, define the zero extension by
\begin{equation}\label{E31}
 \widetilde\phi(x)=
 \begin{cases}
 \phi(x),&x\in U,\\
 0,&x\in\Omega\setminus U,
 \end{cases}
 \quad \widetilde\phi\in C_c^\infty(\Omega).
\end{equation}
We write $\nu|_U=0$ when
$$
 \langle\nu,\widetilde\phi\rangle=0\quad\text{for all }\phi\in C_c^\infty(U).
$$
When the ambient space is clear, we retain the notation $\phi$ for its zero extension. The support is
$$
 \supp\nu=\Omega\setminus
 \bigcup\{U\subset\Omega:U\text{ is open and }\nu|_U=0\}.
$$
In particular, for every $a\in\supp\nu$ and every open neighborhood $U\subset\Omega$ of $a$, there exists $\phi\in C_c^\infty(U)$ with $\langle\nu,\phi\rangle\ne0$. Suppose that $\supp\nu$ is compact and $H\in C^\infty(\Omega)$. Choose an open set $U\subset\Omega$ and $\chi\in\mathcal D(\Omega)$ such that
$$
 \supp\nu\subset U,\quad \chi(x)=1\quad\text{for }x\in U.
$$
The pointwise product
$$
 (\chi H)(x)=\chi(x)H(x),\quad\text{for }x\in\Omega,
$$
belongs to $\mathcal D(\Omega)$ because $\supp(\chi H)\subset\supp\chi$. We define
$$
 \langle\nu,H\rangle=\langle\nu,\chi H\rangle.
$$
This value is independent of the choice of $\chi$. Every distribution with finite support has the form
\begin{equation}\label{E27}
 \nu=\sum_{b\in\supp\nu}\sum_{|\gamma|\leq J_b}c_{b,\gamma}\partial^\gamma\delta_b,
 \quad J_b\in\Nzero,\quad c_{b,\gamma}\in\C,
\end{equation}
by localization at each support point and \cite[Theorems 2.3.1 and 2.3.4]{Hormander2003}. The first theorem gives finite order for each compactly supported piece, and the second gives its representation by derivatives of Dirac distributions.

The Schwartz space $\mathcal S(\R^\ell)$ consists of the smooth functions $\phi$ satisfying $$\sup_x|x^\alpha\partial^\beta\phi(x)|<\infty$$ for every $\alpha,\beta\in\Nzero^\ell$, with the topology defined by these seminorms. Its continuous complex-linear dual $\mathcal S'(\R^\ell)$ is the space of tempered distributions. Our Fourier convention is
\begin{equation}\label{E28}
 \widehat\phi(\xi)=\int_{\R^\ell}e^{-ix\cdot\xi}\phi(x)\dd x,
 \quad \langle\widehat\nu,\phi\rangle=\langle\nu,\widehat\phi\rangle,
\end{equation}
for $\xi\in\R^\ell$, $\phi\in\mathcal S(\R^\ell)$ and $\nu\in\mathcal S'(\R^\ell)$.
The second identity defines the Fourier transform on $\mathcal S'(\R^\ell)$ by duality, as in \cite[Definition 7.1.9]{Hormander2003}.
Here $x\cdot\xi$ is the real Euclidean inner product. On $\C^n$ the phase is $\operatorname{Re}(w\cdot\overline{\xi})$. The Fourier transform is injective on $\mathcal S'$ by \cite[Theorem 7.1.10]{Hormander2003}.

We use Fourier injectivity to prove the corresponding property of the Berezin transform.
\begin{proposition}\label{P1}
For an integer $m\geq0$ and $0\leq c<1$, the transform $\B_{m,n}$ is injective on $\mathcal D_c(\C^n)$, with functions identified almost everywhere. It fixes functions of the form $a+\overline{b}$ with $a,b\in\Hol(\C^n)\cap\Sym(\C^n)$.
\end{proposition}

\begin{proof}
Suppose that $v\in\mathcal D_c(\C^n)$ and $\B_{m,n}[v]=0$.
Using the kernel function $K$ in \eqref{E4}, define
$$
 F(z,\eta)=\int_{\C^n}v(w)K(z\cdot\overline{w})K(w\cdot\eta)
 \dd\mu_{m,n}(w),\quad z,\eta\in\C^n.
$$
Equations \eqref{E41} and \eqref{E42}, with $m\geq0$
and $c<1$, show that $F$ is entire and justify termwise
integration and differentiation. As $\B_{m,n}[v]=0$,
the definition of the Berezin transform gives
$$
 F(z,\overline{z})=K_{m,n}(z,z)\B_{m,n}[v](z)=0
 \quad\text{for }z\in\C^n.
$$
Uniqueness of polarization \cite[Lemma 2.9]{BauerChoeKoo2015}
therefore gives $F\equiv0$. Differentiating under the
integral and using \eqref{E41} at $t=0$, we obtain
$$
 0=\partial_z^\alpha\partial_\eta^\beta F(0,0)
 =\frac{\kappa^2}{(n+|\alpha|)_m(n+|\beta|)_m}
 \int_{\C^n}v(w)\overline{w}^\alpha w^\beta\dd\mu_{m,n}(w)
$$
for every $\alpha,\beta\in\Nzero^n$. The coefficient is nonzero,
so
$$
 \int_{\C^n}v(w)\overline{w}^\alpha w^\beta\dd\mu_{m,n}(w)=0
 \quad\text{for }\alpha,\beta\in\Nzero^n.
$$

To apply Fourier injectivity, write $w=x+iy$ with $x,y\in\R^n$,
identify $w$ with $X=(x,y)\in\R^{2n}$, and set
$$
 \rho(X)=\frac{v(x+iy)|X|^{2m}e^{-|X|^2}}{\pi^n\kappa},
 \quad \kappa=(n)_m.
$$
The growth bound for $v$ and \eqref{E46} with
$r=2m$, $a=1-c$ and $M=0$ give
$$
 |\rho(X)|\leq C e^{-q|X|^2},\quad q=(1-c)/2>0,
$$
for almost every $X\in\R^{2n}$, where $C>0$ depends
only on $v,c,m,n$.
Since
$$
 x_j=\frac{w_j+\overline{w}_j}{2},\quad
 y_j=\frac{w_j-\overline{w}_j}{2i}
 \quad\text{for }j\in\{1,\ldots,n\},
$$
every real coordinate monomial $X^\gamma$ is a finite linear
combination of the monomials $\overline{w}^\alpha w^\beta$.
The preceding vanishing integrals therefore imply
$$
 \int_{\R^{2n}}X^\gamma\rho(X)\dd X=0
 \quad\text{for every }\gamma\in\Nzero^{2n}.
$$
For $\zeta\in\C^{2n}$, define
$$
 \widehat\rho(\zeta)
 =\int_{\R^{2n}}e^{-iX\cdot\zeta}\rho(X)\dd X,
 \quad X\cdot\zeta=\sum_{j=1}^{2n}X_j\zeta_j.
$$
Estimate \eqref{E46} with $r=|\gamma|$, $a=q$ and $M=R$
dominates the differentiated integrand uniformly on
$|\zeta|\leq R$ for $\gamma\in\Nzero^{2n}$ and $R>0$.
Differentiation under the integral gives
$\widehat\rho\in\Hol(\C^{2n})$ and
$$
 \partial_\zeta^\gamma\widehat\rho(0)
 =(-i)^{|\gamma|}
 \int_{\R^{2n}}X^\gamma\rho(X)\dd X=0
 \quad\text{for }\gamma\in\Nzero^{2n}.
$$
The Taylor expansion at the origin gives $\widehat\rho\equiv0$.
Since $\rho\in L^1(\R^{2n})\subset\mathcal S'(\R^{2n})$,
Fourier injectivity \cite[Theorem 7.1.10]{Hormander2003} yields
$\rho=0$ almost everywhere. In its defining formula, the factor
$|X|^{2m}e^{-|X|^2}$ is positive for $X\ne0$, so
$v=0$ almost everywhere. This proves injectivity.

For the fixed-point assertion, let
$a,b\in\Hol(\C^n)\cap\Sym(\C^n)$ and fix $z\in\C^n$.
The bounds \eqref{E41} and \eqref{E46} imply
$aK_z,bK_z\in F^{2,m}(\C^n)$. Reproduction therefore gives
$$
 \B_{m,n}[a](z)
 =\frac{\inner{aK_z}{K_z}_{m,n}}{K_{m,n}(z,z)}
 =\frac{a(z)K_z(z)}{K_{m,n}(z,z)}=a(z).
$$
Conjugating the corresponding identity for $b$ yields
$\B_{m,n}[\overline{b}]=\overline{b}$, which proves the assertion.
\end{proof}

We shall use the following one-dimensional result of Rozenblum and Shirokov.
For $q>0$ and $l\in\Nzero$, let $\Lambda_{q,l}$ consist of the functions $\psi\in C^l(\C)$ satisfying
$$
 e^{-q|w|^2}\partial^\alpha\psi(w)\longrightarrow0
 \quad (|w|\to\infty),\quad
 \text{for all }\alpha\in\Nzero^2\text{ with }|\alpha|\leq l,
$$
where the derivatives are real, and equip it with the norm
\begin{equation}\label{E34}
 \|\psi\|_{q,l}
 =\sup_{w\in\C}e^{-q|w|^2}
 \sum_{|\alpha|\leq l}|\partial^\alpha\psi(w)|.
\end{equation}
Its continuous complex-linear dual $\Lambda'_{q,l}$ is identified with a space of distributions by restriction to $C_c^\infty(\C)$ \cite[Section 2.2]{RozenblumShirokov2013}.
Polynomials in $w,\overline{w}$ and functions $e^{aw+b\overline{w}}$ with arbitrary $a,b\in\C$ belong to $\Lambda_{q,l}$, so the pairings below are defined.
In the following form of their theorem, $\nu$ denotes the weighted
distribution $\omega F$ in their notation, where
$\omega(w)=\pi^{-1}e^{-|w|^2}$.

\begin{theorem}[Rozenblum and Shirokov {\cite[Theorem 6.8]{RozenblumShirokov2013}}]\label{T5}
Let $q>0$, $l,N\in\Nzero$, and $\nu\in\Lambda'_{q,l}$.
Suppose that, for every $M\in\N$ and every choice of $\zeta_1,\ldots,\zeta_M\in\C$, we have
\begin{align*}
 \operatorname{rank}\bigl[\langle\nu,w^j\overline{w}^k\rangle\bigr]_{j,k=0}^M&\leq N\quad\text{and}\quad
 \operatorname{rank}\bigl[\langle\nu,e^{w\overline{\zeta}_j+\overline{w}\zeta_k}\rangle\bigr]_{j,k=1}^M\leq N.
 \end{align*}
Then $\supp\nu$ consists of at most $N$ points.
\end{theorem}

\section{Finite support and an algebraic consequence of the kernel}\label{S3}

We first apply Theorem \ref{T5} to one-dimensional projections of a distribution on $\C^n$. The projections require pairings with functions that are not compactly supported, so we begin by extending the pairing in \eqref{E26}. Suppose
$$
 \nu=\sum_{|\gamma|\leq L}\partial^\gamma h_\gamma,
 \quad |h_\gamma(w)|\leq Ce^{-q|w|^2}
 \quad\hbox{almost everywhere},
$$
where $q,C>0$, $L\in\Nzero$, each $h_\gamma$ is measurable, and the bound holds for every $\gamma\in\Nzero^{2n}$ with $|\gamma|\leq L$. All derivatives in this representation are real. For $z,\eta\in\C^n$, define
\begin{equation}\label{E29}
 \langle\nu,e^{z\cdot\overline{w}+w\cdot\eta}\rangle
 =\sum_{|\gamma|\leq L}(-1)^{|\gamma|}\int_{\C^n}
 h_\gamma(w)\partial^\gamma e^{z\cdot\overline{w}+w\cdot\eta}\dd V(w).
\end{equation}
We write $\C[w,\overline{w}]$ for the algebra of polynomials in
$w,\overline{w}$.
More generally, we admit functions of either form
\begin{align*}
 H(w)&=p(w,\overline{w})e^{z\cdot\overline{w}+w\cdot\eta},\quad p\in\C[w,\overline{w}],\quad z,\eta\in\C^n,\\
 H(w)&=\phi(w_1)e^{A\cdot w+B\cdot\overline{w}},
 \quad\phi\in C_c^\infty(\C),\quad A,B\in\C^n.
 \end{align*}
For either form of $H$, we extend \eqref{E29} by setting
\begin{equation}\label{E43}
 \langle\nu,H\rangle
 =\sum_{|\gamma|\leq L}(-1)^{|\gamma|}
 \int_{\C^n}h_\gamma(w)\partial^\gamma H(w)\dd V(w).
\end{equation}
Absolute convergence follows from \eqref{E46} with $a=q$.
To differentiate \eqref{E29}, use the identity
$$
 \partial_z^\alpha\partial_\eta^\beta
 e^{z\cdot\overline{w}+w\cdot\eta}
 =\overline{w}^\alpha w^\beta e^{z\cdot\overline{w}+w\cdot\eta},
 \quad\text{for }\alpha,\beta\in\Nzero^n.
$$
For $M>0$ and fixed $\alpha,\beta$, the product rule bounds the corresponding differentiated integrands in \eqref{E29}, uniformly for $|z|+|\eta|\leq M$, by
$$
 C_M(1+|w|)^N e^{-q|w|^2+M|w|},\quad w\in\C^n,
$$
where $C_M>0$ and $N\in\Nzero$ depend on $M$ and the derivative orders, but not on $z,\eta,w$. By \eqref{E46} with $a=q$, differentiation under the integral proves that the pairing in \eqref{E29} is entire in $(z,\eta)$. Its derivatives are the pairings with the corresponding polynomial multiples of exponentials.

To show that these pairings depend only on $\nu$, define
\begin{equation}\label{E32}
 \chi(w)=
 \begin{cases}
  1,& |w|\leq1,\\[2pt]
  \displaystyle\frac{e^{-1/(4-|w|^2)}}
  {e^{-1/(4-|w|^2)}+e^{-1/(|w|^2-1)}},&1<|w|<2,\\[6pt]
  0,&|w|\geq2.
 \end{cases}
\end{equation}
Then $\chi\in C_c^\infty(\C^n)$ and $0\leq\chi\leq1$. For $R\geq1$, put $\chi_R(w)=\chi(w/R)$. Each function $H$ considered above satisfies $\chi_RH\in C_c^\infty(\C^n)$, and for $\gamma\in\Nzero^{2n}$ with $|\gamma|\leq L$, the product rule gives
$$
 \partial^\gamma(\chi_R H)
 =\chi_R\partial^\gamma H+
 \sum_{\substack{\beta\leq\gamma\\\beta\ne0}}
 \binom{\gamma}{\beta}R^{-|\beta|}
 (\partial^\beta\chi)(w/R)\partial^{\gamma-\beta}H.
$$
The terms in the sum are supported in $\{R\leq|w|\leq2R\}$. Their integrals against $h_\gamma$ are bounded in absolute value by
$$
 C_H\int_{|w|\geq R}(1+|w|)^N
 e^{-q|w|^2+M|w|}\dd V(w)\longrightarrow0
 \quad(R\to\infty).
$$
Here $C_H>0$ and $N\in\Nzero$ may depend on $H$ and the fixed cutoff, but not on $R$. We take $M=|z|+|\eta|$ for $H(w)=p(w,\overline{w})e^{z\cdot\overline{w}+w\cdot\eta}$, including $M=0$ for a polynomial, and $M=|A|+|B|$ for $H(w)=\phi(w_1)e^{A\cdot w+B\cdot\overline{w}}$. Formula \eqref{E46} gives the vanishing tail and justifies dominated convergence for the first term, yielding
\begin{equation}\label{E33}
 \langle\nu,H\rangle=\lim_{R\to\infty}\langle\nu,\chi_RH\rangle.
\end{equation}
Each pairing on the right is an ordinary distribution pairing. Its limit is thus independent of the chosen representation of $\nu$.

With this extension, finite rank of the Laplace transform implies finite support.

\begin{theorem}\label{T4}
Suppose that a distribution $\nu$ on $\C^n$ has a representation
\begin{equation}\label{E8}
 \nu=\sum_{|\gamma|\leq L}\partial^\gamma h_\gamma,
 \quad |h_\gamma(w)|\leq C e^{-q|w|^2}
\end{equation}
for some $q>0$, $C>0$ and $L\in\Nzero$, where $\gamma\in\Nzero^{2n}$ and each $h_\gamma$ is measurable with the displayed bound holding almost everywhere. Suppose also that, for some $r\in\N$, its Laplace transform satisfies
\begin{equation}\label{E9}
 \inner{\nu}{e^{z\cdot\overline{w}+w\cdot\eta}}
 =\sum_{l=1}^r a_l(z)b_l(\eta),
 \quad a_l,b_l\in\Hol(\C^n)\cap\Sym(\C^n),
\end{equation}
for $z,\eta\in\C^n$. Then $\nu$ has finite support.
\end{theorem}

\begin{proof}
Let $e_1=(1,0,\ldots,0)\in\C^n$. For arbitrary independent
parameters $A,B\in\C^n$, define a linear functional on
$C_c^\infty(\C)$ by
\begin{equation}\label{E10}
 \langle\nu_{A,B},\phi\rangle
 =\langle\nu,\phi(w_1)e^{A\cdot w+B\cdot\overline{w}}\rangle,
 \quad\text{for }\phi\in C_c^\infty(\C).
\end{equation}
By \eqref{E43} and \eqref{E33}, this pairing is defined
and independent of the representation in \eqref{E8}.
To verify the weighted space condition of Theorem \ref{T5},
fix $q'\in(0,q)$. For $\phi\in\Lambda_{q',L}$, define
$\langle\nu_{A,B},\phi\rangle$ by the integral formula
\eqref{E43} with
$H(w)=\phi(w_1)e^{A\cdot w+B\cdot\overline{w}}$.
For a nonempty compact set $E\subset\C^n\times\C^n$, put
$$
 M_E=\sup_{(A,B)\in E}(|A|+|B|).
$$
The norm \eqref{E34} yields the following bound for $\phi\in\Lambda_{q',L}$
and real multi-indices $\alpha\in\Nzero^2$ with $|\alpha|\leq L$.
$$
 |\partial^\alpha\phi(w_1)|
 \leq\|\phi\|_{q',L}e^{q'|w_1|^2}
 \leq\|\phi\|_{q',L}e^{q'|w|^2}.
$$
Applying the product rule in \eqref{E43} to
$H(w)=\phi(w_1)e^{A\cdot w+B\cdot\overline{w}}$ for these
$C^L$ functions and using \eqref{E8}, we obtain
$$
 |\langle\nu_{A,B},\phi\rangle|
 \leq C_E\|\phi\|_{q',L}
 \int_{\C^n}e^{-(q-q')|w|^2+M_E|w|}\dd V(w),
 \quad\text{for }(A,B)\in E,
$$
where $C_E>0$ depends on $E$ and the fixed data in
\eqref{E8}, but not on $\phi$ or $(A,B)\in E$.
By \eqref{E46} with $a=q-q'>0$, the integral is finite,
so \eqref{E10} extends to an element
$\nu_{A,B}\in\Lambda'_{q',L}$. The extension is unique because
$C_c^\infty(\C)$ is dense in $\Lambda_{q',L}$ for the norm
\eqref{E34} \cite[Section 2.2, p. 1286]{RozenblumShirokov2013}.

It remains to verify the two rank conditions in
Theorem \ref{T5}. For $\zeta,\omega\in\C$, take
$\phi(w_1)=e^{\zeta\overline{w}_1+w_1\omega}$
in this extension. Formula \eqref{E9} gives
$$
 \langle\nu_{A,B},e^{\zeta\overline{w}_1+w_1\omega}\rangle
 =\sum_{l=1}^r a_l(B+\zeta e_1)b_l(A+\omega e_1).
$$
For every $M\in\N$ and every choice of $\zeta_j,\omega_j\in\C$, $1\leq j\leq M$, define $U_M,V_M\in\C^{M\times r}$ by
$$
 (U_M)_{jl}=a_l(B+\zeta_j e_1),\quad
 (V_M)_{jl}=b_l(A+\omega_j e_1),
 \quad 1\leq j\leq M,\quad 1\leq l\leq r.
$$
These matrices satisfy
$$
 \bigl[\langle\nu_{A,B},
 e^{\zeta_j\overline{w}_1+w_1\omega_k}\rangle\bigr]_{j,k=1}^M
 =U_MV_M^{\mathsf T},
$$
where $\mathsf T$ denotes the ordinary transpose. The Gaussian estimate used in \eqref{E29} also permits differentiation at $\zeta=\omega=0$, which gives
$$
 \langle\nu_{A,B},\overline{w}_1^p w_1^k\rangle
 =\sum_{l=1}^r(\partial_{z_1}^p a_l)(B)
 (\partial_{\eta_1}^k b_l)(A),
 \quad\text{for }p,k\in\Nzero.
$$
For every $M\in\Nzero$, define $\widetilde U_M,\widetilde V_M\in\C^{(M+1)\times r}$ by
$$
 (\widetilde U_M)_{pl}=(\partial_{z_1}^p a_l)(B),\quad
 (\widetilde V_M)_{pl}=(\partial_{\eta_1}^p b_l)(A),
 \quad 0\leq p\leq M,\quad 1\leq l\leq r.
$$
The preceding identity yields the second factorization
$$
 \bigl[\langle\nu_{A,B},\overline{w}_1^p w_1^k\rangle\bigr]_{p,k=0}^M
 =\widetilde U_M\widetilde V_M^{\mathsf T}.
$$
Taking $\omega_j=\overline{\zeta}_j$ in the first factorization
and transposing both matrices gives the required bounds
\begin{align*}
 \rank\bigl[\langle\nu_{A,B},e^{w_1\overline{\zeta}_j+\overline{w}_1\zeta_k}\rangle\bigr]_{j,k=1}^M
 &=\rank(V_MU_M^{\mathsf T})\leq r,\\
 \rank\bigl[\langle\nu_{A,B},w_1^p\overline{w}_1^k\rangle\bigr]_{p,k=0}^M
 &=\rank(\widetilde V_M\widetilde U_M^{\mathsf T})\leq r.
\end{align*}
Since $q'>0$ and $\nu_{A,B}\in\Lambda'_{q',L}$, Theorem \ref{T5}, with $q=q'$, $l=L$ and $N=r$, now gives
$$
 |\supp\nu_{A,B}|\leq r
 \quad\text{for all }A,B\in\C^n.
$$

To show that the union of these supports is finite,
we establish analytic dependence on $A,B$. For $\phi\in C_c^\infty(\C)$
and $\alpha,\beta\in\Nzero^n$, applying
$\partial_A^\alpha\partial_B^\beta$ formally to
the integral in \eqref{E43} gives
$$
 \sum_{|\gamma|\leq L}(-1)^{|\gamma|}
 \int_{\C^n}h_\gamma(w)
 \partial^\gamma\!\left[
 \phi(w_1)w^\alpha\overline{w}^\beta e^{A\cdot w+B\cdot\overline{w}}
 \right]\dd V(w).
$$
On a compact parameter set $E$, its integrands are bounded by
$$
 C_{E,\phi,\alpha,\beta}(1+|w|)^{|\alpha|+|\beta|}
 e^{-q|w|^2+M_E|w|},
$$
where $C_{E,\phi,\alpha,\beta}>0$ is independent of $w$, $(A,B)\in E$ and $\gamma$ with $|\gamma|\leq L$. Formula \eqref{E46} with $a=q$ justifies differentiation under the integral, so
$$
 (A,B)\longmapsto\langle\nu_{A,B},\phi\rangle
 \quad\hbox{is entire on }\C^n\times\C^n.
$$
Put
$$
 S_1=\bigcup_{A,B\in\C^n}\supp\nu_{A,B}.
$$
Suppose that $c_1,\ldots,c_{r+1}$ are distinct points of $S_1$. For each $j\in\{1,\ldots,r+1\}$, choose $(A_j,B_j)$ with $c_j\in\supp\nu_{A_j,B_j}$, and choose pairwise disjoint open neighborhoods $\Omega_j$ of the points $c_j$. By the definition of support, there exists $\phi_j\in C_c^\infty(\C)$ such that
$$
 \supp\phi_j\subset\Omega_j,\quad
 \langle\nu_{A_j,B_j},\phi_j\rangle\ne0.
$$
For $j\in\{1,\ldots,r+1\}$, the entire function
$$
 F_j(A,B)=\langle\nu_{A,B},\phi_j\rangle
$$
satisfies $F_j(A_j,B_j)\ne0$ and hence $F_j\not\equiv0$. The identity theorem recalled in Section \ref{S2} gives
$$
 \prod_{j=1}^{r+1}F_j\not\equiv0.
$$
There is therefore a parameter pair $(A_0,B_0)$ for which all $F_j(A_0,B_0)$ are nonzero. At these parameters, we obtain
$$
 \supp\nu_{A_0,B_0}\cap\Omega_j\ne\varnothing
 \quad(1\leq j\leq r+1),\quad
 r+1\leq|\supp\nu_{A_0,B_0}|\leq r,
$$
where the lower bound uses the disjointness of the $\Omega_j$. This contradiction proves $|S_1|\leq r$.

We now recover a support restriction on $\nu$ from the common support $S_1$. For arbitrary $\phi\in C_c^\infty(\C\setminus S_1)$, use the zero extension in \eqref{E31} to set
$$
 a(w)=
 \begin{cases}
 \phi(w_1),&w_1\notin S_1,\\
 0,&w_1\in S_1,
 \end{cases}
 \quad w\in\C^n.
$$
Define $v_\phi=a\nu$ by the multiplication rule in \eqref{E26}, so that
$$
 \langle v_\phi,\psi\rangle=\langle\nu,a\psi\rangle,
 \quad\text{for }\psi\in C_c^\infty(\C^n).
$$
For $\beta\in\Nzero^{2n}$ with $|\beta|\leq L$, put
$$
 H_\beta(w)=
 \sum_{\substack{\gamma\in\Nzero^{2n},\ \beta\leq\gamma\\|\gamma|\leq L}}
 (-1)^{|\gamma-\beta|}\binom{\gamma}{\beta}
 (\partial^{\gamma-\beta}a)(w)h_\gamma(w).
$$
The distributional product rule gives
$$
 v_\phi=\sum_{|\beta|\leq L}\partial^\beta H_\beta.
$$
All derivatives of $a$ are bounded, so for $\beta\in\Nzero^{2n}$ with $|\beta|\leq L$, the finite sum defining $H_\beta$ satisfies
$$
 |H_\beta(w)|\leq C_\phi e^{-q|w|^2}
 \quad\hbox{almost everywhere},\quad
 H_\beta\in L^1(\C^n),
$$
where $C_\phi>0$ depends on $\phi$, but not on $w$ or $\beta$. These integrable coefficients extend the pairing to $\psi\in\mathcal S(\R^{2n})$ by
$$
 \langle v_\phi,\psi\rangle
 =\sum_{|\beta|\leq L}(-1)^{|\beta|}
 \int_{\C^n}H_\beta(w)\partial^\beta\psi(w)\dd V(w).
$$
The estimate
$$
 |\langle v_\phi,\psi\rangle|
 \leq\sum_{|\beta|\leq L}\|H_\beta\|_{L^1}
 \|\partial^\beta\psi\|_{L^\infty}
$$
proves continuity in the Schwartz topology and hence $v_\phi\in\mathcal S'(\R^{2n})$.

For arbitrary $\xi\in\C^n$, write $\xi_{\R}=(\operatorname{Re}\xi,\operatorname{Im}\xi)\in\R^{2n}$. The definitions \eqref{E26} and \eqref{E28} give
$$
 \widehat{\partial^\beta H_\beta}(\xi)
 =(i\xi_{\R})^\beta\widehat{H_\beta}(\xi),
 \quad\text{for }\beta\in\Nzero^{2n},\ |\beta|\leq L.
$$
Since $H_\beta\in L^1(\C^n)$, the Fourier transform of $v_\phi$ is therefore represented by the continuous function
$$
 \widehat{v_\phi}(\xi)
 =\sum_{|\beta|\leq L}(i\xi_{\R})^\beta
 \int_{\C^n}H_\beta(w)
 e^{-i\operatorname{Re}(w\cdot\overline{\xi})}\dd V(w).
$$
The choice $A=-i\overline{\xi}/2$ and $B=-i\xi/2$ for this fixed $\xi$ gives
$$
 A\cdot w+B\cdot\overline{w}
 =-\frac{i}{2}(w\cdot\overline{\xi}+\overline{w}\cdot\xi)
 =-i\operatorname{Re}(w\cdot\overline{\xi}),
$$
and, for a real multi-index $\beta\in\Nzero^{2n}$, we have
$$
 \partial^\beta e^{A\cdot w+B\cdot\overline{w}}
 =(-i\xi_{\R})^\beta e^{A\cdot w+B\cdot\overline{w}}.
$$
Substituting the finite sum for $H_\beta$ and using the product rule, we obtain
\begin{align*}
 \widehat{v_\phi}(\xi)
 &=\sum_{|\gamma|\leq L}(-1)^{|\gamma|}
 \int_{\C^n}h_\gamma(w)
 \sum_{\beta\leq\gamma}\binom{\gamma}{\beta}
 (\partial^{\gamma-\beta}a)(w)
 \partial^\beta e^{A\cdot w+B\cdot\overline{w}}\dd V(w)\\
 &=\sum_{|\gamma|\leq L}(-1)^{|\gamma|}
 \int_{\C^n}h_\gamma(w)
 \partial^\gamma\!\left[a(w)e^{A\cdot w+B\cdot\overline{w}}\right]\dd V(w)\\
 &=\langle\nu_{A,B},\phi\rangle=0.
 \end{align*}
The last equality follows from $\supp\nu_{A,B}\subset S_1$ and the fact that $\phi$ vanishes near $S_1$. Fourier injectivity \cite[Theorem 7.1.10]{Hormander2003} now yields $v_\phi=0$.

Let $\psi\in C_c^\infty(\C^n)$ be arbitrary with
$$
 \supp\psi\subset\{w\in\C^n:w_1\notin S_1\}.
$$
Its first-coordinate projection
$$
 K_\psi=\{w_1:w\in\supp\psi\}
$$
is compact and contained in $\C\setminus S_1$. Choose $\phi\in C_c^\infty(\C\setminus S_1)$ equal to one on a neighborhood of $K_\psi$. Then $a\psi=\psi$, so
$$
 \langle\nu,\psi\rangle
 =\langle a\nu,\psi\rangle
 =\langle v_\phi,\psi\rangle=0.
$$
By the definition of support,
$$
 \supp\nu\subset\{w\in\C^n:w_1\in S_1\}.
$$
For each $j\in\{1,\ldots,n\}$, the same argument with $w_j$ in place of $w_1$ and the $j$-th coordinate vector in place of $e_1$ gives a finite set $S_j\subset\C$ such that $|S_j|\leq r$ and $\supp\nu\subset\{w:w_j\in S_j\}$. These inclusions give
$$
 \supp\nu\subset\bigcap_{j=1}^n\{w\in\C^n:w_j\in S_j\}
 =S_1\times\cdots\times S_n,
$$
which is finite.
\end{proof}

We next combine local boundedness with vanishing derivatives of the Laplace transform to eliminate distributions with finite support. Recall that $\Delta_w$ is the scaled Laplacian defined by \eqref{E25}, with $w$ in place of $z$. We use the pairing defined in Section \ref{S2} between a compactly supported distribution and a smooth function.

\begin{proposition}\label{P2}
Let $m\geq1$ be an integer and put $d=n+m-1$. Suppose that $\nu=\Delta_w^d\rho-h$ has finite support, where $\rho,h\in L^\infty_{\mathrm{loc}}(\C^n)$. For $z,\eta\in\C^n$, let
$$
 R(z,\eta)=\inner{\nu}{e^{z\cdot\overline{w}+w\cdot\eta}}.
$$
If
\begin{equation}\label{E12}
 \partial_z^\alpha R(0,\eta)=0\quad(|\alpha|<m),\quad
 \partial_\eta^\beta R(z,0)=0\quad(|\beta|<m),
\end{equation}
for all $\alpha,\beta\in\Nzero^n$ and $z,\eta\in\C^n$, then $\nu=0$ and $R=0$.
\end{proposition}

\begin{proof}
We first use local boundedness to bound the orders in the
representation \eqref{E27}. Write
$$
 \nu=\sum_{a\in\supp\nu}
 \sum_{|\gamma|\leq J_a}c_{a,\gamma}\partial^\gamma\delta_a,
 \quad
 J_a=\max\{|\gamma|:c_{a,\gamma}\ne0\},
$$
where $\gamma\in\Nzero^{2n}$ and $\partial^\gamma$ denotes
differentiation in the real coordinates of $\C^n$.

Fix an arbitrary $a\in\supp\nu$ and choose $0<r<1$ such that
the ball $B=B(a,r)$ satisfies
$$
 \overline B\cap\supp\nu=\{a\}.
$$
For an arbitrary $\phi\in C_c^\infty(\C^n)$ supported in the
unit ball, set
$$
 \phi_\varepsilon(w)=\phi\!\left(\frac{w-a}{\varepsilon}\right),
 \quad
 \supp\phi_\varepsilon=a+\varepsilon\supp\phi\subset B,
 \quad 0<\varepsilon<r.
$$
Since $\Delta_w^d$ has real differential order $2d$,
\eqref{E26} and $(-1)^{2d}=1$ give
$$
 \langle\nu,\phi_\varepsilon\rangle
 =\int_B\rho(w)\Delta_w^d\phi_\varepsilon(w)\dd V(w)
 -\int_B h(w)\phi_\varepsilon(w)\dd V(w).
$$
Differentiating $\phi_\varepsilon$ gives the following identity for $0<\varepsilon<r$ and $\zeta\in\C^n$.
$$
 (\Delta_w^d\phi_\varepsilon)(a+\varepsilon\zeta)
 =\varepsilon^{-2d}(\Delta_\zeta^d\phi)(\zeta).
$$
The change of variables $w=a+\varepsilon\zeta$ gives
$$
 dV(w)=\varepsilon^{2n}\dd V(\zeta),
 \quad
 \supp(\Delta_\zeta^d\phi)\subset\supp\phi
 \subset(B-a)/\varepsilon.
$$
Both transformed integrals may therefore be taken over $\C^n$.
Using $d=n+m-1$, we obtain
\begin{equation}\label{E11}
 \begin{aligned}
 |\langle\nu,\phi_\varepsilon\rangle|
 &\leq
 \|\rho\|_{L^\infty(B)}
 \varepsilon^{2n-2d}
 \|\Delta_\zeta^d\phi\|_{L^1(\C^n)}
 +\|h\|_{L^\infty(B)}
 \varepsilon^{2n}\|\phi\|_{L^1(\C^n)}\\
 &=O(\varepsilon^{2-2m})
 \quad(\varepsilon\to0^+).
 \end{aligned}
\end{equation}

Put $J=J_a$ and suppose that $J>2m-2$.
Choose $\gamma_0\in\Nzero^{2n}$ such that
$|\gamma_0|=J$ and $c_{a,\gamma_0}\ne0$.
To extract this coefficient, use the cutoff in \eqref{E32} and set
$$
 \phi(X)=\chi(3X)\frac{X^{\gamma_0}}{\gamma_0!},
 \quad X\in\R^{2n}.
$$
Then $\supp\phi\subset\{|X|\leq2/3\}$, and $\chi(3X)=1$
near zero. Hence, for every
$\gamma\in\Nzero^{2n}$ with $|\gamma|\leq J$, we have
$$
 \partial^\gamma\phi(0)=
 \begin{cases}
  1,&\gamma=\gamma_0,\\
  0,&\gamma\ne\gamma_0.
 \end{cases}
$$
The support relations $\supp\phi_\varepsilon\subset B$ and
$B\cap\supp\nu=\{a\}$, together with \eqref{E26}, give
\begin{align*}
 \langle\nu,\phi_\varepsilon\rangle
 &=\sum_{|\gamma|\leq J}
 c_{a,\gamma}(-1)^{|\gamma|}
 \partial^\gamma\phi_\varepsilon(a)\\
 &=\sum_{|\gamma|\leq J}
 c_{a,\gamma}(-1)^{|\gamma|}
 \varepsilon^{-|\gamma|}\partial^\gamma\phi(0)\\
 &=(-1)^Jc_{a,\gamma_0}\varepsilon^{-J}.
 \end{align*}
Combining this equality with \eqref{E11}, we obtain
$$
 0<|c_{a,\gamma_0}|
 =\varepsilon^J|\langle\nu,\phi_\varepsilon\rangle|
 \leq C_\phi\varepsilon^{J-(2m-2)}
 \longrightarrow0
 \quad(\varepsilon\to0^+),
$$
where $C_\phi>0$ is independent of $\varepsilon$.
This contradiction proves
$$
 J_a\leq2m-2
 \quad\text{for every }a\in\supp\nu.
$$

We next express this order bound in terms of the Laplace
transform. Writing $w=x+iy$ with $x,y\in\R^n$ gives
$$
 z\cdot\overline{w}+w\cdot\eta
 =(z+\eta)\cdot x+i(\eta-z)\cdot y.
$$
Applying \eqref{E26} to the finite sum in \eqref{E27} gives
\begin{equation}\label{E52}
 R(z,\eta)
 =\sum_{a\in\supp\nu}
 e^{z\cdot\overline{a}+a\cdot\eta}P_a(z,\eta),
 \quad z,\eta\in\C^n,
\end{equation}
where
$$
 P_a(z,\eta)=
 \sum_{\substack{\alpha,\beta\in\Nzero^n\\
                  |\alpha|+|\beta|\leq2m-2}}
 (-1)^{|\alpha|+|\beta|}
 c_{a,(\alpha,\beta)}
 (z+\eta)^\alpha\bigl(i(\eta-z)\bigr)^\beta.
$$
Here $c_{a,(\alpha,\beta)}$ is the coefficient of
$\partial_x^\alpha\partial_y^\beta\delta_a$ in \eqref{E27},
with absent coefficients set equal to zero. In particular,
$$
 \deg P_a\leq2m-2
 \quad\text{for every }a\in\supp\nu.
$$

For every $\alpha\in\Nzero^n$ with $|\alpha|<m$ and
$\eta\in\C^n$, equations \eqref{E52} and \eqref{E12} give
\begin{align*}
 0
 &=\partial_z^\alpha R(0,\eta)\\
 &=\sum_{a\in\supp\nu}e^{a\cdot\eta}
 \left.
 \partial_z^\alpha
 \bigl(e^{z\cdot\overline{a}}P_a(z,\eta)\bigr)
 \right|_{z=0}.
 \end{align*}
Applying the second identity in \eqref{E12} in the same way,
we obtain, for every $\beta\in\Nzero^n$ with $|\beta|<m$
and $z\in\C^n$,
 \begin{align*}
 0
 &=\partial_\eta^\beta R(z,0)\\
 &=\sum_{a\in\supp\nu}e^{z\cdot\overline{a}}
 \left.
 \partial_\eta^\beta
 \bigl(e^{a\cdot\eta}P_a(z,\eta)\bigr)
 \right|_{\eta=0}.
 \end{align*}
The coefficients in the first identity are polynomials in $\eta$,
and those in the second identity are polynomials in $z$.
Since the points $a\in\supp\nu$ are pairwise distinct,
so are their conjugates $\overline{a}$.
The linear independence of exponential functions over polynomials
\cite[p. 3032, proof of Theorem 3.5]{BauerChoeKoo2015},
applied to the two identities, and the product rule give
 \begin{align*}
 0
 &=\left.
 \partial_z^\alpha
 \bigl(e^{z\cdot\overline{a}}P_a(z,\eta)\bigr)
 \right|_{z=0}\\
 &=\partial_z^\alpha P_a(0,\eta)
 +\sum_{\substack{\delta\in\Nzero^n\\
                   \delta\leq\alpha,\ \delta\ne\alpha}}
 \binom{\alpha}{\delta}
 \overline{a}^{\alpha-\delta}
 \partial_z^\delta P_a(0,\eta)
  \end{align*}
  and
 \begin{align*}
  0
 &=\left.
 \partial_\eta^\beta
 \bigl(e^{a\cdot\eta}P_a(z,\eta)\bigr)
 \right|_{\eta=0}\\
 &=\partial_\eta^\beta P_a(z,0)
 +\sum_{\substack{\delta\in\Nzero^n\\
                   \delta\leq\beta,\ \delta\ne\beta}}
 \binom{\beta}{\delta}
 a^{\beta-\delta}
 \partial_\eta^\delta P_a(z,0)
 \end{align*}
for every $a\in\supp\nu$.
Starting with $\alpha=0$ and $\beta=0$, induction on
$|\alpha|$ and $|\beta|$ gives
$$
 \partial_z^\alpha P_a(0,\eta)=0,\quad
 \partial_\eta^\beta P_a(z,0)=0
$$
for every $a\in\supp\nu$, $z,\eta\in\C^n$, and every
$\alpha,\beta\in\Nzero^n$ with $|\alpha|<m$ and $|\beta|<m$. These identities exclude all monomials of $z$-degree less
than $m$ or $\eta$-degree less than $m$. Together with
$\deg P_a\leq2m-2$, the Taylor expansion therefore gives
$$
 P_a(z,\eta)=
 \sum_{\substack{\alpha,\beta\in\Nzero^n\\
                  |\alpha|\geq m,\ |\beta|\geq m\\
                  |\alpha|+|\beta|\leq2m-2}}
 \frac{
  (\partial_z^\alpha\partial_\eta^\beta P_a)(0,0)
 }{\alpha!\beta!}
 z^\alpha\eta^\beta
 =0,
$$
because the index set is empty. Equation \eqref{E52} now gives
$R\equiv0$.

Finally, \eqref{E27} expresses $\nu$ as a finite sum of
derivatives of Dirac distributions, so
$\nu\in\mathcal S'(\R^{2n})$.
By the Fourier convention \eqref{E28}, its Fourier transform
is represented by
 \begin{align*}
 \widehat\nu(\xi)
 &=\left\langle
 \nu,e^{-i\operatorname{Re}(w\cdot\overline{\xi})}
 \right\rangle=R\!\left(-\frac{i\xi}{2},-\frac{i\overline{\xi}}{2}\right)
 =0
 \end{align*}
 for every $\xi\in\C^n$.
Fourier injectivity
\cite[Theorem 7.1.10]{Hormander2003} now gives $\nu=0$.
\end{proof}
For a complex variable $s$, we denote by $\C[s]$ the algebra
of holomorphic polynomials in $s$ with complex coefficients.
The next lemma converts the vanishing of
$A_zA_\eta(Q(z\cdot\eta)F)$ into a decomposition of $F$.
It applies, in particular, to $Q$ in \eqref{E30}.

\begin{lemma}\label{L7}
Let $m\geq1$ be an integer, $Q\in\C[s]$ a polynomial of degree $m-1$, and $F\in\Hol(\C^n\times\C^n)$. If
\begin{equation}\label{E13}
 A_zA_\eta\bigl(Q(z\cdot\eta)F(z,\eta)\bigr)=0,
\end{equation}
for $z,\eta\in\C^n$, then
$$
 F(z,\eta)=F(z,0)+F(0,\eta)-F(0,0).
$$
\end{lemma}

\begin{proof}
Recall the definitions of $A_z$ and $A_\eta$ in Lemma \ref{L1}.
For $\alpha,\beta\in\Nzero^n$, we have
\begin{equation}\label{E44}
 A_zA_\eta(z^\alpha\eta^\beta)
 =\left(\prod_{j=0}^{m-1}(|\alpha|-j)(|\beta|-j)\right)
 z^\alpha\eta^\beta.
\end{equation}
The scalar factor is nonzero exactly when $|\alpha|\geq m$
and $|\beta|\geq m$. Termwise differentiation of the Taylor
series and \eqref{E13} therefore show that the coefficient
of $z^\alpha\eta^\beta$ in $Q(z\cdot\eta)F(z,\eta)$ vanishes
whenever both inequalities hold.

Fix arbitrary $a,b\in\C^n$ with $a\cdot b\ne0$ and define
\begin{equation}\label{E35}
 \varphi(\zeta,\omega)=F(a\zeta,b\omega)
 =\sum_{p,q\in\Nzero}c_{p,q}\zeta^p\omega^q,
 \quad \zeta,\omega\in\C.
\end{equation}
Under this substitution, each monomial $z^\alpha\eta^\beta$
becomes $a^\alpha b^\beta\zeta^{|\alpha|}\omega^{|\beta|}$.
Hence the preceding coefficient condition gives, for every
$p,q\in\Nzero$ with $p,q\geq m$,
\begin{equation}\label{E36}
 \left.
 \partial_\zeta^p\partial_\omega^q
 \bigl[Q((a\cdot b)\zeta\omega)\varphi(\zeta,\omega)\bigr]
 \right|_{(\zeta,\omega)=(0,0)}=0.
\end{equation}

To use \eqref{E36}, we collect the terms in \eqref{E35}
with the same degree difference $p-q$ into the power series
defined for $j\in\mathbb Z$ by
$$
 H_j(t)=
 \begin{cases}
  \displaystyle\sum_{k=0}^\infty c_{k+j,k}t^k,&j\geq0,\\[4pt]
  \displaystyle\sum_{k=0}^\infty c_{k,k-j}t^k,&j<0.
 \end{cases}
$$
For $R>0$, put
$$
 M_R=\max_{|\zeta|,|\omega|\leq R}|\varphi(\zeta,\omega)|.
$$
The Cauchy estimate recalled in Section \ref{S2} gives
$$
 |c_{p,q}|\leq M_RR^{-p-q}
 \quad\text{for }p,q\in\Nzero.
$$
The coefficient estimate proves absolute convergence of the defining
series for $j\in\mathbb Z$ and $t\in\C$ with $|t|<R^2$ and yields
\begin{align*}
 |H_j(t)|
 &\leq M_R\sum_{k=0}^\infty R^{-2k-|j|}|t|^k\\
 &=\frac{M_RR^{-|j|}}{1-|t|/R^2}.
\end{align*}
The same geometric majorant gives uniform convergence on
every closed disc contained in $|t|<R^2$.
Since $R>0$ is arbitrary, each $H_j$ is entire.
The Taylor series in \eqref{E35} converges absolutely at
every point of $\C^2$, so regrouping its terms according
to $p-q$ gives
\begin{equation}\label{E37}
 \varphi(\zeta,\omega)
 =\sum_{j=0}^\infty\zeta^jH_j(\zeta\omega)
 +\sum_{j=1}^\infty\omega^jH_{-j}(\zeta\omega).
\end{equation}

Recall that $Q\in\C[s]$ has degree $m-1$, so we may write
$$
 Q(s)=\sum_{r=0}^{m-1}q_rs^r,
 \quad q_0,\ldots,q_{m-1}\in\C,
 \quad q_{m-1}\ne0.
$$
For $p,q\in\Nzero$ and $r\in\{0,\ldots,m-1\}$,
multiplication by $(\zeta\omega)^r$ gives
$$
 \zeta^p\omega^q(\zeta\omega)^r
 =\zeta^{p+r}\omega^{q+r},
 \quad (p+r)-(q+r)=p-q.
$$
Thus multiplication by $Q((a\cdot b)\zeta\omega)$ preserves
the degree difference in \eqref{E37}.
A term $t^k$ in $Q((a\cdot b)t)H_j(t)$, with
$j\in\mathbb Z$ and $k\in\Nzero$, corresponds to
$$
 \begin{cases}
 \zeta^j(\zeta\omega)^k=\zeta^{k+j}\omega^k,&j\geq0,\\
 \omega^{-j}(\zeta\omega)^k=\zeta^k\omega^{k-j},&j<0.
 \end{cases}
$$
The corresponding bidegrees are $(k+j,k)$ and $(k,k-j)$,
respectively, and their smaller component is $k$.
Terms arising from distinct values of $j$ have distinct
degree differences, so they cannot cancel each other.
For $k\geq m$, both components are at least $m$, and
\eqref{E36} forces the coefficient of $t^k$ in
$Q((a\cdot b)t)H_j(t)$ to vanish.
Consequently, for every $j\in\mathbb Z$, there is a
polynomial $p_j\in\C[t]$, either zero or of degree at most
$m-1$, such that
\begin{equation}\label{E38}
 Q((a\cdot b)t)H_j(t)=p_j(t)
 \quad\text{for }t\in\C.
\end{equation}

Fix $j\in\mathbb Z$. If $p_j\equiv0$, then \eqref{E38}
and $Q((a\cdot b)t)\not\equiv0$ give $H_j\equiv0$.
If $p_j\not\equiv0$, the holomorphy of $H_j$ and
\eqref{E38} show that every zero of $Q((a\cdot b)t)$
is a zero of $p_j$ of at least the same multiplicity.
Hence, $Q((a\cdot b)t)$ divides $p_j(t)$.
Since $a\cdot b\ne0$, the polynomial $Q((a\cdot b)t)$
has degree $m-1$, so we have
$$
 \deg\!\left(\frac{p_j(t)}{Q((a\cdot b)t)}\right)
 =\deg p_j-(m-1)\leq0.
$$
The quotient is therefore constant.
By \eqref{E38}, $H_j$ equals this constant wherever
$Q((a\cdot b)t)\ne0$, and the identity theorem extends
the equality to all of $\C$.
In either case, we obtain
\begin{equation}\label{E39}
 H_j(t)=H_j(0)
 \quad\text{for }j\in\mathbb Z
 \text{ and }t\in\C.
\end{equation}
This argument also covers $m=1$, when $Q$ is a nonzero
constant.

Substituting \eqref{E39} into \eqref{E37}, we obtain
$$
 \varphi(\zeta,\omega)
 =H_0(0)+\sum_{j=1}^\infty\zeta^jH_j(0)
 +\sum_{j=1}^\infty\omega^jH_{-j}(0).
$$
There are no mixed monomials, so comparison with \eqref{E35} gives
$$
 c_{p,q}=0
 \quad\text{for every }p,q\in\N.
$$

To recover the components of $F$, write its Taylor expansion as
$$
 F(z,\eta)=\sum_{\alpha,\beta\in\Nzero^n}
 d_{\alpha,\beta}z^\alpha\eta^\beta,
 \quad d_{\alpha,\beta}\in\C.
$$
Recall from Section \ref{S2} that, for $p,q\in\Nzero$,
the component of bidegree $(p,q)$ is
$$
 F_{p,q}(z,\eta)
 =\sum_{\substack{\alpha,\beta\in\Nzero^n\\
                  |\alpha|=p,\ |\beta|=q}}
 d_{\alpha,\beta}z^\alpha\eta^\beta.
$$
Substitution of $(z,\eta)=(a\zeta,b\omega)$ gives
\begin{align*}
 F(a\zeta,b\omega)
 &=\sum_{p,q\in\Nzero}
\bigg(
 \sum_{\substack{\alpha,\beta\in\Nzero^n\\
                  |\alpha|=p,\ |\beta|=q}}
 d_{\alpha,\beta}a^\alpha b^\beta
 \bigg)\zeta^p\omega^q\\
 &=\sum_{p,q\in\Nzero}
 F_{p,q}(a,b)\zeta^p\omega^q.
\end{align*}
Comparison with \eqref{E35} gives
$c_{p,q}=F_{p,q}(a,b)$ for $p,q\in\Nzero$.
Since $a,b$ were arbitrary subject to $a\cdot b\ne0$,
we have
$$
 F_{p,q}(a,b)=0
 \quad\text{for every }p,q\in\N
 \text{ and }a,b\in\C^n\text{ with }a\cdot b\ne0.
$$
Each $F_{p,q}$ is a polynomial and vanishes on the nonempty
open set $\{(a,b)\in\C^n\times\C^n:a\cdot b\ne0\}$.
The identity theorem recalled in Section \ref{S2} gives
$F_{p,q}\equiv0$ whenever $p,q\geq1$.
The remaining components therefore yield
\begin{align*}
 F(z,\eta)
 &=\sum_{p=0}^\infty F_{p,0}(z,0)
 +\sum_{q=1}^\infty F_{0,q}(0,\eta)\\
 &=F(z,0)+F(0,\eta)-F(0,0),
 \quad z,\eta\in\C^n.
\end{align*}
\end{proof}

\section{Proofs of the main results}\label{S4}

Recall $g_l^*(\eta)=\overline{g_l(\overline{\eta})}$ from
Section \ref{S2}. The kernel decomposition gives a remainder
whose vanishing derivatives will allow us to apply
Proposition \ref{P2}.

\begin{lemma}\label{L8}
Let $n,m,N\geq1$ be integers and let $0\leq c<1/2$.
Suppose that $u\in\mathcal D_c(\C^n)$ and that
$f_l,g_l\in\Hol(\C^n)\cap\Sym(\C^n)$ for
$1\leq l\leq N$, and assume \eqref{E2}.
Put $d=n+m-1$ and, for
$z,\eta\in\C^n$, set
$$
 F(z,\eta)=\sum_{l=1}^N f_l(z)g_l^*(\eta),
 \quad s=z\cdot\eta.
$$
With $P,Q$ from \eqref{E30} and $A_z,A_\eta$ from
Lemma \ref{L1}, define
\begin{equation}\label{E40}
 \begin{aligned}
 G(z,\eta)&=e^{-s}A_zA_\eta\bigl(e^sP(s)F\bigr) \quad\text{and}\quad R(z,\eta)=A_zA_\eta\bigl(Q(s)F\bigr).
 \end{aligned}
\end{equation}
Both $G$ and $R$ are finite sums of products $a(z)b(\eta)$
with $a,b\in\Hol(\C^n)\cap\Sym(\C^n)$.
For $z,\eta\in\C^n$, these functions satisfy
\begin{equation}\label{E15}
 \kappa s^d\M[|w|^{2m}u](z,\eta)
 =e^sG(z,\eta)+R(z,\eta).
\end{equation}
Moreover, for every $\alpha,\beta\in\Nzero^n$ in the
indicated ranges and $z,\eta\in\C^n$, we have
\begin{equation}\label{E16}
 \partial_z^\alpha R(0,\eta)=0\quad(|\alpha|<m),\quad
 \partial_\eta^\beta R(z,0)=0\quad(|\beta|<m).
\end{equation}
\end{lemma}

\begin{proof}
The estimates \eqref{E41} and \eqref{E42} for the kernel $K$ in
\eqref{E4}, with $v=u$ and $c<1$, show that the integral
below defines an entire function and that all derivatives
with respect to the parameters may be taken under the integral
sign. Multiplying
\eqref{E2} by $K(|z|^2)$ and polarizing as in Section
\ref{S2} gives
\begin{equation}\label{E14}
 K(s)F(z,\eta)=\int_{\C^n}u(w)
 K(z\cdot\overline{w})K(w\cdot\eta)\dd\mu_{m,n}(w).
\end{equation}

Recall $P,Q$ from \eqref{E30}, with $\deg P=n-1$ and
$\deg Q=m-1$, and the operators in Lemma \ref{L1}.
By \eqref{E46}, $|w|^{2m}u\in\mathcal D_{(1+c)/2}(\C^n)$.
Since $(1+c)/2<1$, $\M[|w|^{2m}u]$ is defined as in
Section \ref{S2}.
Applying $D_zD_\eta$ to \eqref{E14} and using Lemma
\ref{L1} and \eqref{E1}, we obtain
\begin{align*}
 D_zD_\eta(K(s)F)
 &=\kappa^2\int_{\C^n}u(w)
 e^{z\cdot\overline{w}+w\cdot\eta}\dd\mu_{m,n}(w)\\
 &=\kappa\pi^{-n}\int_{\C^n}|w|^{2m}u(w)
 e^{-|w|^2+z\cdot\overline{w}+w\cdot\eta}\dd V(w)\\
 &=\kappa\M[|w|^{2m}u](z,\eta).
\end{align*}
For $H(z,\eta)=s^dK(s)F(z,\eta)$, equations \eqref{E6},
\eqref{E5} and \eqref{E40} give
\begin{align*}
 \kappa s^d\M[|w|^{2m}u](z,\eta)
 &=s^dD_zD_\eta\bigl(K(s)F\bigr)\\
 &=A_zA_\eta\bigl(s^dK(s)F\bigr)\\
 &=A_zA_\eta\bigl(e^sP(s)F\bigr)
   +A_zA_\eta\bigl(Q(s)F\bigr)\\
 &=e^sG(z,\eta)+R(z,\eta)
 \quad (s=z\cdot\eta\ne0).
\end{align*}
Both sides are entire in $(z,\eta)$, so uniqueness proves
\eqref{E15} also when $s=0$.

To verify the finite sum forms of $G$ and $R$, recall that
$F(z,\eta)=\sum_{l=1}^N f_l(z)g_l^*(\eta)$.
The identities
$$
 e^{-s}E_ze^s=E_z+s,
 \quad e^{-s}E_\eta e^s=E_\eta+s
$$
and the definitions of $A_z,A_\eta$ give
$$
 G=
 \left[\prod_{j=0}^{m-1}(E_z+s-j)\right]
 \left[\prod_{j=0}^{m-1}(E_\eta+s-j)\right]
 \bigl(P(s)F\bigr).
$$
These are differential operators with polynomial
coefficients, as are the operators defining
$R=A_zA_\eta(Q(s)F)$. Expanding their coefficients and
applying the product rule gives
$$
 G,R\in\operatorname{span}\left\{
 \bigl(z^\gamma\partial_z^\alpha f_l(z)\bigr)
 \bigl(\eta^\delta\partial_\eta^\beta g_l^*(\eta)\bigr)
 :\alpha,\beta,\gamma,\delta\in\Nzero^n,
 1\leq l\leq N\right\}.
$$
Conjugation gives $g_l^*\in\Hol(\C^n)\cap\Sym(\C^n)$.
The derivative property from Section \ref{S2} and closure
under multiplication by polynomials show that every factor
$z^\gamma\partial_z^\alpha f_l$ and
$\eta^\delta\partial_\eta^\beta g_l^*$ in this span belongs
to the same class. These are the finite sum forms required
in Lemma \ref{L2} and Theorem \ref{T4}.

To prove \eqref{E16}, apply \eqref{E44} to the normally
convergent Taylor series of $Q(s)F$. Only monomials
$z^\alpha\eta^\beta$ with $|\alpha|,|\beta|\geq m$
survive in $R$. For all $\gamma,\delta\in\Nzero^n$
with $|\gamma|,|\delta|<m$, each nonzero derivative has
positive degree, so
$$
 \left.\partial_z^\gamma z^\alpha\right|_{z=0}=0,
 \quad
 \left.\partial_\eta^\delta\eta^\beta\right|_{\eta=0}=0.
$$
Termwise differentiation gives \eqref{E16}, which completes the proof.
\end{proof}

We now use Theorem \ref{T4} and Proposition \ref{P2} to
eliminate the remainder in Lemma \ref{L8}, then recover
$u$ from its Berezin transform.

\begin{proof}[Proof of Theorem \ref{T1}]
Assume \eqref{E2} and retain the notation $d,s,F,G,R$
of Lemma \ref{L8}. To prove $R=0$, apply Lemma \ref{L2}
to $G$ and obtain
$$
 v\in C^\infty(\C^n)\cap\Sym(\C^n),
 \quad \M[v](z,\eta)=e^sG(z,\eta)
 \quad\text{for }z,\eta\in\C^n.
$$
To represent the remainder in \eqref{E15}, define
\begin{equation}\label{E17}
 \rho(w)=|w|^{2m}u(w)e^{-|w|^2},\quad
 \nu=\kappa\Delta_w^d\rho-v(w)e^{-|w|^2}.
\end{equation}
Set $q=(1-c)/2\in(0,1/2]$. Since
$u\in\mathcal D_c(\C^n)$ and $v\in\mathcal D_{1/2}(\C^n)$,
\eqref{E46} with $a=2q$, $r=2m$ and $M=0$ gives
$$
 |\rho(w)|+|v(w)|e^{-|w|^2}\leq Ce^{-q|w|^2}
 \quad\text{for almost every }w\in\C^n,
$$
where $C>0$ depends on $u,v,m,n,c$, but not on $w$.
Writing $w=x+iy$ and $X=(x,y)\in\R^{2n}$,
we obtain from \eqref{E25} and the multinomial formula
\begin{align*}
 \Delta_w^d
 &=4^{-d}\sum_{\substack{\lambda\in\Nzero^{2n}\\|\lambda|=d}}
 \frac{d!}{\lambda!}\partial_X^{2\lambda}, \quad
 \nu
 =\sum_{\substack{\lambda\in\Nzero^{2n}\\|\lambda|=d}}
 \partial_X^{2\lambda}
 \left(\frac{\kappa d!}{4^d\lambda!}\rho\right)
 -ve^{-|w|^2}.
\end{align*}
The Gaussian bounds give \eqref{E8} with $L=2d$, so the
pairing \eqref{E29} is defined. For $z,\eta,w\in\C^n$,
we have
$$
 \Delta_w e^{z\cdot\overline{w}+w\cdot\eta}
 =s e^{z\cdot\overline{w}+w\cdot\eta}.
$$
Using this identity and the sign $(-1)^{2d}=1$ in
\eqref{E29} and then substituting \eqref{E15}, we obtain
\begin{equation}\label{E18}
 \begin{aligned}
 \pi^{-n}\inner{\nu}{e^{z\cdot\overline{w}+w\cdot\eta}}
 &=\kappa s^d\M[|w|^{2m}u](z,\eta)-\M[v](z,\eta)\\
 &=R(z,\eta).
 \end{aligned}
\end{equation}
By Lemma \ref{L8}, $\pi^nR$ is a finite sum with entire
$\Sym(\C^n)$ factors. Theorem \ref{T4}, applied to
\eqref{E18} and the preceding Gaussian representation,
therefore shows that $\nu$ has finite support.
Equation \eqref{E33} identifies the pairing in \eqref{E18}
with the pairing for compactly supported distributions used
in Proposition \ref{P2}.
The bounds
$$
 \kappa\rho,\;ve^{-|w|^2}\in L^\infty_{\mathrm{loc}}(\C^n)
$$
and the vanishing conditions \eqref{E16} for $\pi^nR$
allow us to apply that proposition and obtain $\nu=R=0$.
In view of \eqref{E40} and $\deg Q=m-1$ from
Lemma \ref{L1}, Lemma \ref{L7} now gives
$$
 F(z,\eta)=F(z,0)+F(0,\eta)-F(0,0)
 \quad\text{for }z,\eta\in\C^n.
$$

To recover $u$, define
\begin{align*}
 h(z)&=F(z,0)=\sum_{l=1}^N f_l(z)\overline{g_l(0)},\\
 k(z)&=\sum_{l=1}^N\overline{f_l(0)}
 \bigl(g_l(z)-g_l(0)\bigr).
\end{align*}
Then $h,k\in\Hol(\C^n)\cap\Sym(\C^n)$, $k(0)=0$, and
the preceding decomposition gives
$$
 F(z,\overline{z})
 =F(z,0)+F(0,\overline{z})-F(0,0)
 =h(z)+\overline{k(z)}
 \quad\text{for }z\in\C^n.
$$
For any $c<c'<1/2$, the growth bounds imply
$u-h-\overline{k}\in\mathcal D_{c'}(\C^n)$.
By \eqref{E2} and the reproduction assertion of
Proposition \ref{P1}, we have
$$
 \B_{m,n}[u-h-\overline{k}]
 =\B_{m,n}[u]-\B_{m,n}[h+\overline{k}]=0.
$$
Injectivity in Proposition \ref{P1} yields
$$
 u=h+\overline{k}=\sum_{l=1}^N f_l\overline{g_l}
 \quad\text{almost everywhere on }\C^n.
$$
Conversely, if $u=h+\overline{k}$ almost everywhere and
$\sum_l f_l\overline{g_l}=h+\overline{k}$ with
$h,k\in\Hol(\C^n)\cap\Sym(\C^n)$, then Proposition
\ref{P1} gives
$$
 \B_{m,n}[u]=\B_{m,n}[h+\overline{k}]
 =h+\overline{k}=\sum_{l=1}^N f_l\overline{g_l},
$$
which is \eqref{E2}.
\end{proof}

\begin{remark}\label{R1}
The global bound on $u$ supplies both the Gaussian decay in
Theorem \ref{T4} and the local essential boundedness in Proposition
\ref{P2}. The derivatives in \eqref{E17} are distributional, so no
regularity of $u$ is assumed. Its smooth pluriharmonic representative
is a consequence of Theorem \ref{T1}.
\end{remark}

We next record the kernel identities and integrability
needed for the Toeplitz products. Put
$\K=\operatorname{span}\{K_z:z\in\C^n\}$.
Reproduction shows that $\K$ is dense in $F^{2,m}(\C^n)$.
For $a,b\in\Hol(\C^n)\cap\Sym(\C^n)$ and
$z\in\C^n$, reproduction also gives
\begin{equation}\label{E19}
 T_{\overline{b}}K_z=\overline{b(z)}K_z,\quad
 T_aT_{\overline{b}}K_z=\overline{b(z)}aK_z.
\end{equation}
Products of functions in $\Sym(\C^n)$, multiplied by a
kernel, belong to $L^2(d\mu_{m,n})$. 
 If $u\in\mathcal D_c(\C^n)$ with $0\leq c<1/2$,
then $|u|^2\in\mathcal D_{2c}(\C^n)$ and $2c<1$.
Applying \eqref{E42} with $v=|u|^2$,
$\alpha=\beta=0$ and $\eta=\overline{z}$ gives,
for $z\in\C^n$,
\begin{align*}
 |u(w)K_z(w)|^2e^{-|w|^2}
 &\leq C_z e^{-(1-2c)|w|^2+2|z||w|}
\end{align*}
for almost every $w\in\C^n$, where $C_z>0$ is
independent of $w$. By \eqref{E46} with $a=1-2c>0$,
$r=2m$ and $M=2|z|$, for fixed $z\in\C^n$ we have
$$
 \int_{\C^n}|w|^{2m}
 e^{-(1-2c)|w|^2+2|z||w|}\dd V(w)<\infty.
$$
These identities reduce the product and
commutation problems to Theorem \ref{T1}.

\begin{proof}[Proof of Theorem \ref{T2}]
We verify the operator identities on the dense space $\K$, where
the preceding estimates define all products. The resulting zero
differences extend uniquely by continuity to $F^{2,m}(\C^n)$.
Sufficiency in all three assertions follows from reproduction and
linearity, so we prove necessity.

For part (a), assume $T_\varphi T_\psi=T_u$.
The definition of the Toeplitz operators, together with
\eqref{E19}, gives the following identities for
$p\in\K$ and $z\in\C^n$.
\begin{align*}
 T_{\overline{g}}T_hp
 &=P_{m,n}(\overline{g}hp)=T_{h\overline{g}}p\quad\text{and}\quad
 T_{\overline{g}}T_{\overline{k}}K_z
 =\overline{g(z)k(z)}K_z=T_{\overline{gk}}K_z.
\end{align*}
Expanding $T_\varphi T_\psi$ on $\K$ gives
\begin{equation}\label{E22}
 T_\varphi T_\psi
 =T_{fh+\overline{gk}+h\overline{g}}+T_fT_{\overline{k}}.
\end{equation}
For $z\in\C^n$, \eqref{E19} implies
$$
 \frac{\inner{T_fT_{\overline{k}}K_z}{K_z}_{m,n}}
      {K_{m,n}(z,z)}
 =\frac{\overline{k(z)}\inner{fK_z}{K_z}_{m,n}}
       {K_{m,n}(z,z)}
 =f(z)\overline{k(z)}.
$$
Taking the same normalized pairing in \eqref{E22} and
using $T_\varphi T_\psi=T_u$, we obtain
$$
 \B_{m,n}\bigl[u-fh-\overline{gk}-h\overline{g}\bigr]
 =f\overline{k}.
$$
Choose $c'$ with $c<c'<1/2$. Since
$fh,\overline{gk},h\overline{g}\in\Sym(\C^n)$, the symbol
in brackets belongs to $\mathcal D_{c'}(\C^n)$.
Theorem \ref{T1} gives
$$
 u=fh+\overline{gk}+h\overline{g}+f\overline{k}
  =\varphi\psi
 \quad\text{almost everywhere on }\C^n,
$$
and the pluriharmonicity of $f\overline{k}$ gives
$$
 (\partial_{z_j}f)\overline{\partial_{z_l}k}
 =\partial_{z_j}\partial_{\overline{z}_l}
    (f\overline{k})=0
 \quad\text{for every }j,l\in\{1,\ldots,n\}.
$$
If $f$ is nonconstant, choose $j\in\{1,\ldots,n\}$ and
a nonempty open set $U\subset\C^n$ on which
$\partial_{z_j}f$ has no zeros. The preceding identities
then give
$$
 \partial_{z_l}k=0\text{ on }U
 \quad\text{for every }l\in\{1,\ldots,n\}.
$$
The identity theorem makes $k$ constant. Hence $f$ or $k$ is
constant, which is equivalent to $\overline{\varphi}$ or $\psi$
being holomorphic.

For part (b), assume $T_\varphi T_\psi=0$. Applying part (a)
with $u=0$ gives
$\varphi\psi=0$ almost everywhere, hence everywhere by continuity.
If $\varphi\not\equiv0$, then $\psi$ vanishes on a nonempty open set
and therefore identically by real analyticity.

For part (c), assume $T_\varphi T_\psi=T_\psi T_\varphi$
and put $v=f\overline{k}-h\overline{g}$.
Subtracting the reverse expansion from \eqref{E22} gives
\begin{equation}\label{E23}
 [T_\varphi,T_\psi]
 =T_fT_{\overline{k}}-T_hT_{\overline{g}}-T_v
 \quad\text{on }\K.
\end{equation}
Taking the normalized kernel pairing in \eqref{E23} and using \eqref{E19}, we obtain
$$
 0=\frac{\inner{[T_\varphi,T_\psi]K_z}{K_z}_{m,n}}
         {K_{m,n}(z,z)}
 =v(z)-\B_{m,n}[v](z)
 \quad\text{for }z\in\C^n.
$$
Since $v\in\Sym(\C^n)\subset\mathcal D_{c'}(\C^n)$ for
$0<c'<1/2$, Theorem \ref{T1} applies to
$\B_{m,n}[v]=f\overline{k}-h\overline{g}$ and gives
$v=a+\overline{b}$ almost everywhere for some
$a,b\in\Hol(\C^n)\cap\Sym(\C^n)$.
Both sides are continuous, so this equality holds
everywhere on $\C^n$.

To remove the holomorphic and antiholomorphic terms, set
$$
 f_0=f-f(0),\quad g_0=g-g(0),\quad
 h_0=h-h(0),\quad k_0=k-k(0).
$$
Polarization, with the convention in Section \ref{S2}, gives
$$
 f(z)k^*(\eta)-h(z)g^*(\eta)=a(z)+b^*(\eta)
 \quad\text{for }z,\eta\in\C^n.
$$
Subtracting its values at $(z,0)$ and $(0,\eta)$ and adding
its value at $(0,0)$ yields
\begin{equation}\label{E24}
 f_0(z)k_0^*(\eta)=h_0(z)g_0^*(\eta)
 \quad\text{for }z,\eta\in\C^n.
\end{equation}
If $h_0\equiv k_0\equiv0$, then $\psi$ is constant.
If $h_0\equiv0$ and $k_0\not\equiv0$, choose $\eta_0$
with $k_0^*(\eta_0)\ne0$. Equation \eqref{E24} gives
$f_0\equiv0$, so both symbols are antiholomorphic.
If $k_0\equiv0$ and $h_0\not\equiv0$, choose $z_0$
with $h_0(z_0)\ne0$. The same equation gives
$g_0\equiv0$, so both symbols are holomorphic.

If $h_0\not\equiv0$ and $k_0\not\equiv0$, choose
$\eta_0,z_0\in\C^n$ with
$k_0^*(\eta_0)\ne0$ and $h_0(z_0)\ne0$, and set
$$
 c_0=\frac{g_0^*(\eta_0)}{k_0^*(\eta_0)}\in\C.
$$
Evaluating \eqref{E24} first at $\eta=\eta_0$ and then
at $z=z_0$ gives
\begin{align*}
 f_0(z)=c_0h_0(z)\quad \text{and}\quad c_0h_0(z_0)k_0^*(\eta)=h_0(z_0)g_0^*(\eta)
\end{align*}
for $z,\eta\in\C^n$.
Since $h_0(z_0)\ne0$, the second equality gives
$g_0^*(\eta)=c_0k_0^*(\eta)$ for $\eta\in\C^n$.
Setting $\eta=\overline{z}$ and using the first equality,
we obtain
\begin{align*}
 \varphi(z)-\varphi(0)
 &=f_0(z)+\overline{g_0(z)}\\
 &=c_0\bigl(h_0(z)+\overline{k_0(z)}\bigr)\\
 &=c_0\bigl(\psi(z)-\psi(0)\bigr)
 \quad\text{for }z\in\C^n.
\end{align*}
Thus, $\varphi-c_0\psi$ is constant. This completes the proof.
\end{proof}

\section{A singular symbol and the role of the global bound}\label{S6}

The symbol $u_0$ in \eqref{E20} shows why a bound only
at infinity does not suffice. We first verify its integrability, growth at infinity and
local singularity.

\begin{lemma}\label{L9}
Let $n\geq4$ be an integer, and let $u_0$ be defined by
\eqref{E20}, with an arbitrary value at zero.
Then $u_0z^\alpha\in L^2(d\mu_{1,n})$ for
$\alpha\in\Nzero^n$. In particular,
$u_0\in L^2(d\mu_{1,n})$. Moreover, 
 $|u_0(z)|\leq|z|^2+3$
for $z\in\C^n\text{ with }|z|\geq1$,
 and
 \begin{align*}
 \operatorname*{ess\,sup}_{B(0,r)}|u_0|&=\infty
 \quad\text{for every }r>0.
\end{align*}
Consequently, $u_0$ has no pluriharmonic representative
on $\C^n$.
\end{lemma}

\begin{proof}
For $z\in\C^n\setminus\{0\}$, put
$t=|z|^2$ and $q_1=|z_1|^2/t\in[0,1]$. Formula
\eqref{E20} becomes
$$
 u_0(z)=q_1t-1-(1-q_1)(t^{-1}+t^{-2}),
$$
which gives
\begin{equation}\label{E48}
 |u_0(z)|
 \leq t+1+t^{-1}+t^{-2}
 \leq
 \begin{cases}
  4t^{-2},&0<t\leq1,\\
  t+3,&t\geq1.
 \end{cases}
\end{equation}
To verify square integrability, let $d\sigma$ be normalized
surface measure on
$S^{2n-1}=\{\zeta\in\C^n:|\zeta|=1\}$.
With $z=r\zeta$, $r>0$, and $t=r^2$, polar integration
in \eqref{E1} gives
\begin{equation}\label{E49}
 \begin{aligned}
 d\mu_{1,n}(r\zeta)
 &=\frac1{n\pi^n}\frac{2\pi^n}{(n-1)!}
   r^{2n+1}e^{-r^2}\dd r\,d\sigma(\zeta)\\
 &=\frac{t^ne^{-t}}{n!}\dd t\,d\sigma(\zeta).
\end{aligned}
\end{equation}
Since $n\geq4$, \eqref{E48} and \eqref{E49} give
\begin{align*}
 \int_{|z|<1}|u_0(z)|^2\dd\mu_{1,n}(z)
 &\leq\frac{16}{n!}\int_0^1t^{n-4}\dd t
 =\frac{16}{n!(n-3)}<\infty,
 \end{align*}
 and
 \begin{align*}
 \int_{|z|\geq1}|u_0(z)|^2\dd\mu_{1,n}(z)
 &\leq\frac1{n!}\int_1^\infty(t+3)^2t^ne^{-t}\dd t
 <\infty.
\end{align*}
Thus, $u_0\in L^2(d\mu_{1,n})$, and the bound
$|u_0(z)|\leq|z|^2+3$ for $|z|\geq1$ gives the claimed
growth at infinity. Since
$|z^\alpha|^2\leq t^{|\alpha|}$, the same estimates give
$u_0z^\alpha\in L^2(d\mu_{1,n})$ for
$\alpha\in\Nzero^n$.

We next prove that $u_0$ is not locally essentially bounded
at zero. If $0<t\leq1$ and $q_1\leq1/2$, then
\eqref{E20} gives
$$
 u_0(z)
 \leq\frac t2-1-\frac12(t^{-1}+t^{-2})
 \leq-\frac1{2t^2}.
$$
For arbitrary $r,M>0$, put
$\rho=\min\{r,1,(2M)^{-1/4}\}$ and define
$$
 U=\left\{z\in\C^n:0<|z|<\rho,\
 |z_1|^2<\frac{|z|^2}{2}\right\}.
$$
For $z\in U$, the preceding bound and $|z|<\rho$ give
$$
 |u_0(z)|=-u_0(z)\geq\frac1{2|z|^4}>M.
$$
The set $U$ is nonempty and open, so its Lebesgue
measure $V(U)=\int_U\dd V$ is positive. We therefore have
$$
 V\bigl(\{z\in B(0,r):|u_0(z)|>M\}\bigr)
 \geq V(U)>0.
$$
Since $M>0$ is arbitrary, we obtain
$$
 \operatorname*{ess\,sup}_{B(0,r)}|u_0|=\infty
 \quad\text{for every }r>0.
$$
Every pluriharmonic function is locally bounded, so $u_0$
cannot agree almost everywhere with a pluriharmonic
function on $\C^n$. This completes the proof.
\end{proof}

The remaining assertion concerns the Berezin transform,
which we compute directly from its kernel integral.

\begin{proof}[Proof of Theorem \ref{T3}]
By Lemma \ref{L9}, it remains to prove
$\B_{1,n}[u_0](z)=|z_1|^2$. We compute the integrals against
monomials and then use the kernel expansion. For
$\alpha=(\alpha_1,\ldots,\alpha_n)\in\Nzero^n$, put
$$
 x=n+|\alpha|\geq4,
 \quad
 N_\alpha=\|w^\alpha\|_{1,n}^2
 =\frac{\alpha!x}{n}.
$$
Recall the normalized surface measure $d\sigma$ from
\eqref{E49}. By the spherical integral formula in
\cite{Rudin1980}, we have
\begin{equation}\label{E45}
 \int_{S^{2n-1}}|\zeta^\gamma|^2\dd\sigma(\zeta)
 =\frac{\gamma!(n-1)!}{(n+|\gamma|-1)!},
 \quad \gamma\in\Nzero^n.
\end{equation}
Let $e_1=(1,0,\ldots,0)\in\Nzero^n$.
Applying \eqref{E45} to $\alpha+e_1$ and $\alpha$ yields
$$
 \frac{
 \displaystyle\int_{S^{2n-1}}
 |\zeta_1|^2|\zeta^\alpha|^2\dd\sigma(\zeta)}
 {\displaystyle\int_{S^{2n-1}}
 |\zeta^\alpha|^2\dd\sigma(\zeta)}
 =
 \frac{(\alpha_1+1)(x-1)!}{x!}
 =
 \frac{\alpha_1+1}{x}.
$$
Moreover, \eqref{E45} and the value of $N_\alpha$ imply
$$
 \frac{1}{n!N_\alpha}
 \int_{S^{2n-1}}|\zeta^\alpha|^2\dd\sigma(\zeta)
 =\frac{1}{x!}.
$$
Since \eqref{E20} becomes
$$
 u_0(\sqrt t\,\zeta)
 =
 t|\zeta_1|^2-1
 -(1-|\zeta_1|^2)(t^{-1}+t^{-2}),
 \quad t>0,\ \zeta\in S^{2n-1},
$$
these two spherical identities and \eqref{E49} give
\begin{equation}\label{E21}
 \begin{aligned}
 \frac1{N_\alpha}
 \int_{\C^n}u_0(w)|w^\alpha|^2\dd\mu_{1,n}(w)
 &=\frac{\alpha_1+1}{x\,x!}
   \int_0^\infty t^{x+1}e^{-t}\dd t-1\\
 &\quad-\frac1{x!}
   \left(1-\frac{\alpha_1+1}{x}\right)
   \int_0^\infty
   (t^{x-1}+t^{x-2})e^{-t}\dd t\\
 &=\frac{(\alpha_1+1)(x+1)!}{x\,x!}-1\\
 &\quad-\left(1-\frac{\alpha_1+1}{x}\right)
   \frac{(x-1)!+(x-2)!}{x!}\\
 &=\frac{(\alpha_1+1)(x+1)}x-1
   -\left(1-\frac{\alpha_1+1}{x}\right)\frac1{x-1}\\
 &=\frac{\alpha_1x}{x-1}.
 \end{aligned}
\end{equation}

For $\alpha,\beta\in\Nzero^n$ with $\alpha\ne\beta$,
choose $j$ such that $\alpha_j\ne\beta_j$.
The integral against $\overline{w}^\alpha w^\beta$
is absolutely convergent by Lemma \ref{L9} and the
Cauchy-Schwarz inequality.
Write $w_k=r_ke^{i\theta_k}$, where $r_k>0$ and
$0\leq\theta_k<2\pi$ for $1\leq k\leq n$, and put
$r=(r_1,\ldots,r_n)$. Since $u_0(w)=u_0(r)$ and
$|w|^2=|r|^2$, Fubini's theorem gives
\begin{align*}
 &\int_{\C^n}u_0(w)\overline{w}^\alpha w^\beta
 \dd\mu_{1,n}(w)\\
 &\quad=\frac1{n\pi^n}
 \left(
 \int_{(0,\infty)^n}
 u_0(r)|r|^2e^{-|r|^2}
 \prod_{k=1}^n r_k^{\alpha_k+\beta_k+1}
 \dd r_1\cdots\dd r_n
 \right)\\
 &\quad\quad\times
 \prod_{k=1}^n
 \int_0^{2\pi}
 e^{i(\beta_k-\alpha_k)\theta_k}\dd\theta_k
 =0,
\end{align*}
where the last equality follows from
$\alpha_j\ne\beta_j$ and
$$
 \int_0^{2\pi}
 e^{i(\beta_j-\alpha_j)\theta_j}\dd\theta_j=0.
$$
Combining this with \eqref{E21}, we obtain
\begin{equation}\label{E50}
 \int_{\C^n}u_0(w)\overline{w}^\alpha w^\beta
 \dd\mu_{1,n}(w)
 =
 \begin{cases}
 \displaystyle
 N_\alpha\frac{\alpha_1(n+|\alpha|)}
 {n+|\alpha|-1},&\alpha=\beta,\\[4pt]
 0,&\alpha\ne\beta.
 \end{cases}
\end{equation}

To apply \eqref{E50} to the kernel expansion, note that
Lemma \ref{L9} and \eqref{E46} give
\begin{equation}\label{E51}
 \int_{\C^n}|u_0(w)|e^{M|w|}\dd\mu_{1,n}(w)
 \leq
 \|u_0\|_{L^2(d\mu_{1,n})}
 \left(
 \int_{\C^n}e^{2M|w|}\dd\mu_{1,n}(w)
 \right)^{1/2}
 <\infty,
\end{equation}
 where $M\geq0$.
Recall $K$ from \eqref{E4} with $m=1$.
For fixed $z\in\C^n$, \eqref{E47} bounds the double series
of absolute values in the expansion of $|K(z\cdot\overline{w})|^2$
by $e^{2|z||w|}$.
Estimate \eqref{E51} therefore permits termwise integration.

For $\alpha_1\geq1$, the definition of $N_\alpha$ gives
$$
 \frac{\alpha_1(n+|\alpha|)}
 {(n+|\alpha|-1)N_\alpha}
 =
 \frac{n}{(\alpha-e_1)!(n+|\alpha|-1)}
 =
 \frac1{N_{\alpha-e_1}},
$$
whereas the diagonal integral in \eqref{E50} is zero
when $\alpha_1=0$.
Using these identities and \eqref{E50}, followed by the
substitution $\beta=\alpha-e_1$, we obtain
\begin{align*}
 K(|z|^2)\B_{1,n}[u_0](z)
 &=\int_{\C^n}u_0(w)
   |K(z\cdot\overline{w})|^2\dd\mu_{1,n}(w)\\
 &=\sum_{\alpha,\beta\in\Nzero^n}
   \frac{z^\alpha\overline{z}^\beta}{N_\alpha N_\beta}
   \int_{\C^n}u_0(w)\overline{w}^\alpha w^\beta
   \dd\mu_{1,n}(w)\\
 &=\sum_{\substack{\alpha\in\Nzero^n\\\alpha_1\geq1}}
   \frac{|z^\alpha|^2}{N_{\alpha-e_1}}\\
 &=|z_1|^2
   \sum_{\beta\in\Nzero^n}\frac{|z^\beta|^2}{N_\beta}\\
 &=|z_1|^2K(|z|^2).
\end{align*}
Dividing by $K(|z|^2)>0$ completes the proof.
\end{proof}

\begin{remark}\label{R3}
In $\B_{1,n}[u_0]=z_1\overline{z_1}$, both factors belong to
$\Sym(\C^n)$, while $u_0$ satisfies a polynomial bound at infinity.
Its local singularity is the only obstruction to the hypotheses of
Theorem \ref{T1}.
\end{remark}
\noindent\textbf{Data Availability.}
Data sharing is not applicable to this article as no datasets
were generated or analysed during the current study.
\noindent\textbf{Conflict of interest.}
The authors declare that they have no conflict of interest.
\noindent\textbf{Use of AI.}
The author used AI tools to assist with literature searches and to check the
manuscript for formatting, spelling, and grammatical errors.

\end{document}